\documentclass{paper}

\title{Regularized Saddle-Free Newton: A Globally Convergent and Efficient Non-Convex Newton Method}
\shorttitle{\textbf{Regularized Saddle-Free Newton}}

\author[1]{\textbf{Cooper Simpson}\thanks{This material is based upon work supported by the U.S. Department of Energy, Office of Science, Office of Advanced Scientific Computing Research, Department of Energy Computational Science Graduate Fellowship under Award Number DE-SC0026073.}}
\author[2]{\textbf{Stephen Becker}}
\affil[1]{Applied Mathematics, University of Washington Seattle}
\affil[ ]{\texttt{rscooper@uw.edu}}
\affil[2]{Applied Mathematics, University of Colorado Boulder}
\affil[ ]{\texttt{stephen.becker@colorado.edu}}

\date{\today}

\newcommand{\bmsu}[2]{\bm{#1}_{(#2)}}

\newcommand{\sigmamink}[1]{\underline{\sigma}_{(#1)}}
\newcommand{\hatsigmamin}{\hat{\underline{\sigma}}}
\newcommand{\hatsigmamink}[1]{\hat{\underline{\sigma}}_{(#1)}}

\begin{document}

    \maketitle

    \begin{abstract}
        We present a novel second-order method for smooth unconstrained non-convex optimization which we call Regularized Saddle-Free Newton (R-SFN). In particular, we introduce a non-linear transformation of the Hessian which ensures it is positive definite at each iteration by approximating the regularized matrix absolute value. With a particular form of gradient-based regularization and an appropriate deterministic perturbation, our method converges globally to approximate second-order stationarity with \(\OO(\epsilon^{-3/2})\) iteration complexity. Moreover, our method inherits the property of local quadratic convergence that is central to Newton-type methods. We describe an efficient matrix-free Krylov subspace method for computing the update via Lanczos function approximation (LFA), ensuring our algorithm is scalable to higher dimensional problems. Furthermore, we detail a simple linesearch procedure that circumvents knowledge of any global constants. Using the CUTEst optimization benchmark, we empirically show that R-SFN is competitive with Adaptive Regularization with Cubics (ARC), which is considered among the state of the art for general non-convex solvers.
    \end{abstract}


    
    \section{Introduction}\label{sec:intro}
    
        We consider the unconstrained optimization problem
        \begin{equation}\label{eq:optim-prob}
            \min_{\bm{x} \in \R^n}\; f(\bm{x}) ,
        \end{equation}
        for a twice continuously differentiable function \(f:\R^n\to\R\), where we make no assumptions on the convexity of the objective. To solve this problem we propose the following Newton-type update rule:
        \begin{equation}\label{eq:rsfn}
            \bmsu{x}{k+1} = \bmsu{x}{k} - \eta_{(k)} \left(\left(\nabla^2f(\bmsu{x}{k})\right)^2 + \lambda_{(k)}\I\right)^{-1/2} \nabla f(\bmsu{x}{k}) + \bmsu{\xi}{k} ,
        \end{equation}
        which we call Regularized Saddle-Free Newton (R-SFN). The stepsize \(\eta_{(k)}\) and the regularization \(\lambda_{(k)}\) are non-negative scalars, and \(\bmsu{\xi}{k}\) is some perturbation --- all with a possible dependence on \(\bmsu{x}{k}\). Our method draws from three sources of inspiration: Saddle-Free Newton (SFN), which uses the absolute value of the Hessian; recent results for convex Regularized Newton, which use a similar gradient regularization term; and Cubic Newton, which ensures a step in directions of negative curvature.
        Under further assumptions, we show in \Cref{sec:convergence} that R-SFN achieves order-\(\epsilon\) approximate second-order stationarity in at most \(\OO(\epsilon^{-3/2})\) iterations; is asymptotically second-order stationary; and exhibits local quadratic convergence. \Cref{sec:computation} provides details on an efficient matrix-free implementation of \Cref{eq:rsfn} via the Lanczos procedure and a simple linesearch that requires no knowledge of the Hessian Lipschitz constant. \Cref{sec:experiments} compares the performance of R-SFN on the CUTEst optimization benchmark to a version of Adaptive Regularization with Cubics (ARC) \parencite{dussault-orban}.

\begin{figure}[tbp]
            \centering
            \includegraphics[width=0.49\textwidth]{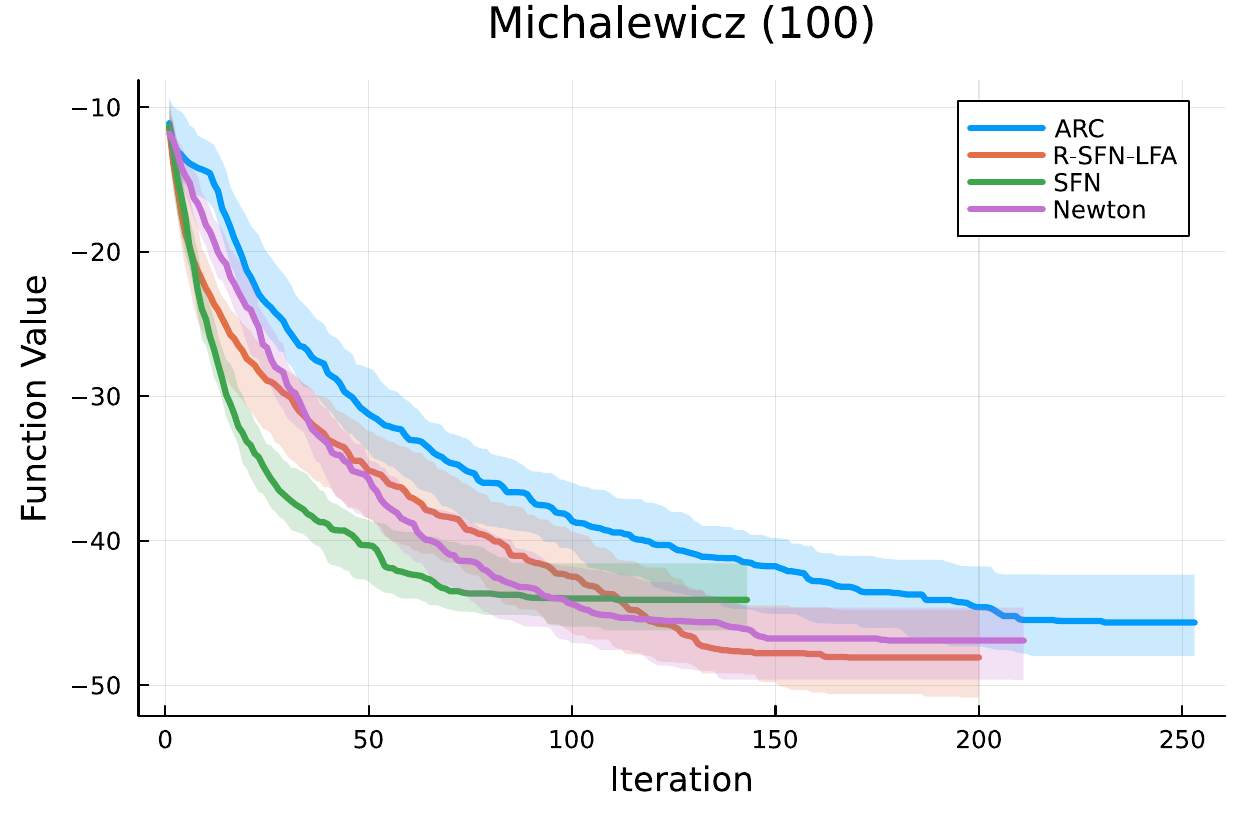}
            \hfill
            \includegraphics[width=0.49\textwidth]{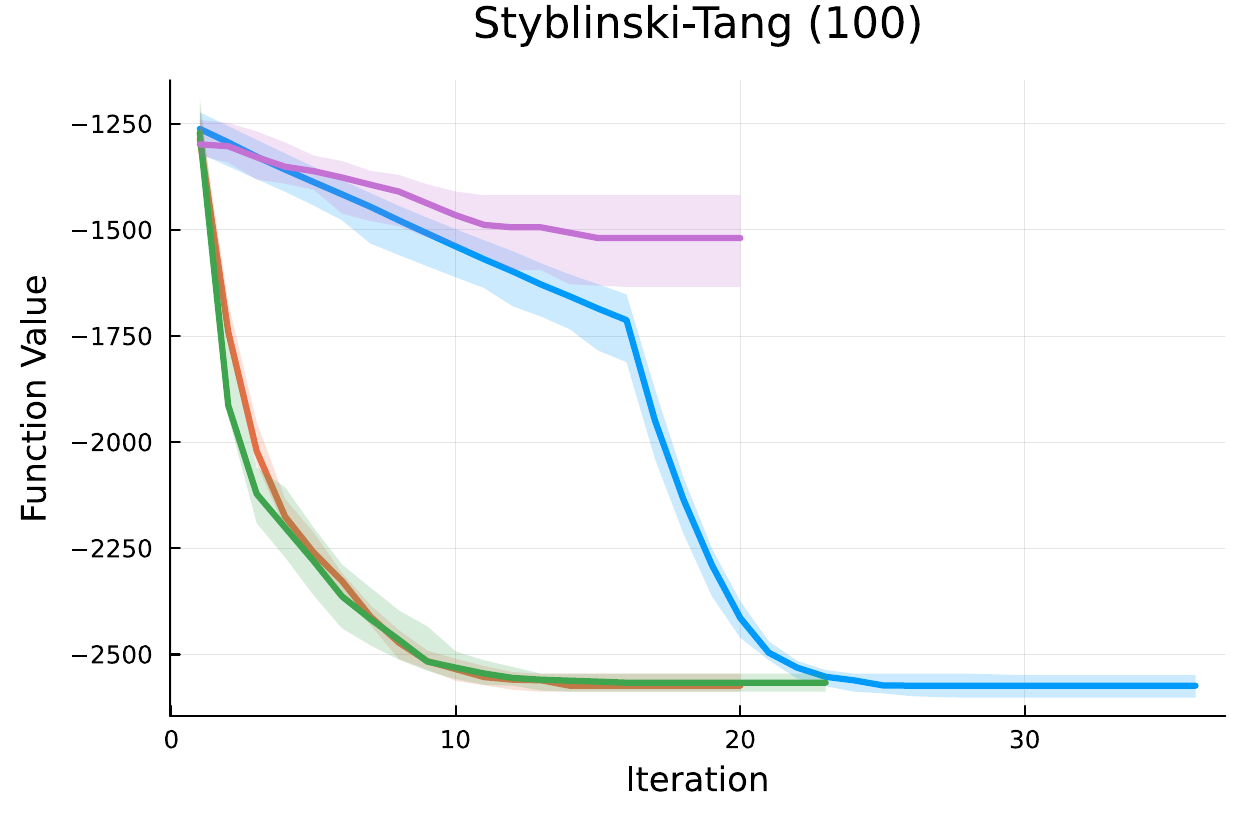}
            \caption{\small Performance of Newton-type methods on the minimization of \(100\)-dimensional Michalewicz and Styblinski-Tang non-convex test functions. The solid line represents the median and the shaded region captures the middle 50\% of the data over 50 initializations.}
            \label{fig:intro}
        \end{figure}

        A preview of our experimental results is shown in \Cref{fig:intro}. A backtracking Newton method performs well on the Michalewicz problem, matching the performance of the other Newton-type methods; however, that same method gets stuck at a saddle point on the Styblinski-Tang problem. In contrast, robust methods such as ARC and our proposed R-SFN work consistently well in both scenarios. SFN also performs comparably well across both problems, but, as we will see, it lacks strong theoretical backing. See \Cref{sec:experiments} for details.

        \subsection{A Motivating Example}\label{sec:motivation}
        
            To motivate R-SFN, we consider a simple example\footnote{A similar example appears in \parencite{paternain}.} based on the two-dimensional quadratic \(f(\bm{x}) = x_1^2 - \gamma x_2^2\),
            %
            %
            parameterized by \(\gamma>0\). This function is unbounded below, and so has no minima, but it does have a saddle point at \((0,0)\). Consider minimizing this objective using a perturbed Newton method,
            where we can easily write out the form of the update as\footnote{\label{fn:notation}We briefly change notation here by putting the iteration counter in the superscript, so that the subscript can be used to indicate coordinate.}:
            \[
                \bmsu{x}{k+1} = \bmsu{x}{k} - \begin{bmatrix}\frac{1}{2}&0\\0&-\frac{1}{2\gamma}\end{bmatrix} \begin{bmatrix} 2x^{(k)}_1\\-2\gamma x^{(k)}_2\end{bmatrix} + \bmsu{\xi}{k} = \bmsu{x}{k} - \bmsu{x}{k} + \bmsu{\xi}{k}=\bmsu{\xi}{k} .
            \]
            If the perturbation were zero, then we see that Newton's method converges in a single step to the saddle point from any initialization. The extremely fast convergence independent of the conditioning is encouraging, but we want to avoid the saddle point. While a non-zero perturbation does technically achieve this, it is hardly an improvement, since it is just a random walk. Let us make a minor modification to our update
            and use the absolute value of the Hessian; this yields the following iteration\cref{fn:notation}:
            \[
                \bmsu{x}{k+1} = \bmsu{x}{k} - \begin{bmatrix}\frac{1}{2}&0\\0&\frac{1}{2\gamma}\end{bmatrix} \begin{bmatrix}2x^{(k)}_1\\-2\gamma x^{(k)}_2\end{bmatrix} + \bmsu{\xi}{k} = \begin{bmatrix}0\\2x^{(k)}_2\end{bmatrix} + \bmsu{\xi}{k} .
            \]
            Without perturbation, the saddle point is avoided unless the initial iterate lies in the subspace \((x_1,0)\), and the fast, condition-number-independent rate is preserved. The take-away message is that when the gradient has no component in the negative eigenspace of the Hessian, SFN can still converge to a saddle point, but the iterates will escape the saddle point exponentially fast given an arbitrarily small nonzero perturbation.
            
            This simple example\footnote{Which we are certainly not the first to observe.} highlights the extremes of Newton's method, and suggests a simple modification to make it more robust. For this reason, the absolute value modification has been used as a heuristic for decades. However, it also makes clear that the absolute value does not necessarily ensure saddle avoidance as the moniker given to this approach, saddle-free, would seem to suggest. Indeed, some type of probabilistic argument or the introduction of other mechanisms to the iteration is needed to avoid "bad subspaces".
    
        \subsection{Related Work}\label{sec:related-work}

            Broadly, one may consider a simplified\footnote{The complete behavior may be more complicated, e.g., Cubic Newton and R-SFN may take an explicit step even when the gradient is zero.} Newton-type update of the following form:
            \begin{equation}\label{eq:newton-type-update}
                \bmsu{x}{k+1} = \bmsu{x}{k} - \eta_{(k)}\bmsu{B}{k}^{-1}\nabla f(\bmsu{x}{k}) ,
            \end{equation}
            where \(\bmsu{B}{k}\) is a matrix that depends on \(\bmsu{x}{k}\). \Cref{tab:newton-variants} outlines various Newton-type methods relevant to our work. Our method can be seen as a combination of Regularized Newton and Saddle-Free Newton.
         
            \begin{table}[tbp]
                \centering
                \resizebox{\linewidth}{!}{%
                \begin{tabular}{llccccc}
                    \toprule
                    Method & \(\bmsu{B}{k}\) & \(\eta_{(k)}\) & \(\lambda_{(k)}\) & Global Conv. & Non-Convex & Fast Impl.\\ 
                    \midrule\midrule
                    Newton & \(\bmsu{H}{k}\) & \((0,1]\) & 0 & \xmark & \xmark & \cmark \\
                    Reg. Newton \cite{doikov,mishchenko} & \(\bmsu{H}{k}+\lambda_{(k)}\I\) & 1 & \(\sqrt{M\|\bmsu{g}{k}\|}\) & \cmark & \xmark & \cmark \\
                    AICN \cite{hanzely} & \(\bmsu{H}{k}\) & \(\tfrac{-1+\sqrt{1+2G}}{G}\) & 0 & \cmark & \xmark & \cmark \\
                    SFN \cite{nocedal-wright,dauphin} & \(\left|\bmsu{H}{k}\right|\) & \((0,1]\) & 0 & \xmark & \cmark & \xmark \\
                    LRSFN \cite{roseberry} & \(\left|\bmsu{H}{k}\right|_{[r]}+\lambda\I\) & \((0,1]\) & \((0,1]\) & \xmark & \cmark & \cmark \\
                    NCN \cite{paternain} & \(\left|\bmsu{H}{k}\right|_m\) & 1 & 0 & \cmark & \cmark & \xmark \\
                    Cubic Newton \cite{cubic-newton} & \(\bmsu{H}{k}+\lambda_{(k)}\I\) & 1 & \(\tfrac{M}{2}\|\bmsu{x}{k+1}-\bmsu{x}{k}\|\) & \cmark & \cmark & \cmark \\
                    \textbf{R-SFN (Ours)} & \(\left(\bmsu{H}{k}^2 + \lambda_{(k)}\I\right)^{1/2}\) & \((0,1]\) & \(M\|\bmsu{g}{k}\|\) & \cmark & \cmark & \cmark \\
                    \bottomrule
                \end{tabular}
                }
                \caption{\small Newton-type methods in the form of \Cref{eq:newton-type-update}, where the gradient and Hessian are denoted as \(\bmsu{g}{k}\) and \(\bmsu{H}{k}\), respectively. \(M\) is a Hessian Lipschitz constant, \(G\) is a local smoothness constant, \(|\cdot|_{[r]}\) indicates a rank-\(r\) approximation, and \(|\cdot|_m\) indicates small eigenvalues replaced by \(m\).
                The last column indicates existence of a matrix-free implementation suitable for high dimensions, which may have been developed in subsequent work; we simply cite the original source.}
                \label{tab:newton-variants}
            \end{table}

            \paragraph{Newton's Method} A naive application of Newton's method may prove ineffective, as we have seen in \Cref{fig:intro} and \Cref{sec:motivation}. For non-convex objectives, the Hessian need not be positive definite, so the Newton update is not a descent direction, which can result in convergence to saddle points or even maxima. Local quadratic convergence of Newton's method is one of the canonical results in the field \parencite{boyd-vandenberghe,nocedal-wright}, yet, even with a linesearch in the strictly convex case, Newton's method need not converge \parencite{newton-failure} without additional specialized assumptions.

            \paragraph{Globalized Newton} Recent work of \parencite{mishchenko} and \parencite{doikov}, and the generalization of these ideas in \parencite{doikov2024super}, showed that for a convex objective function, an appropriately regularized Newton's method will converge globally from any initialization. In particular, with a Lipschitz continuous Hessian and regularization proportional to the gradient norm, this method will converge at a rate of \(\OO(1/k^2)\). In the same setting, \parencite{hanzely} developed the first stepsize schedule for damped Newton, obtaining the same global rate. Both methods also maintain local superlinear convergence. Other globalization strategies to circumvent the convergence shortcomings of Newton's method and extend to the non-convex regime have also been investigated. One of the most notable is Cubic Newton \parencite{cubic-newton}, which achieves global \(\OO(k^{-2/3})\) convergence and local quadratic convergence. Adaptive Regularization with Cubics (ARC) was introduced as an improvement of Cubic Newton \parencite{arc-1,arc-2}; the strong convergence characteristics are maintained, while an adaptive regularization term makes the algorithm much more practical. Trust Region (TR) methods, which are closely related to ARC, solve a subproblem for a search direction that is constrained to lie in a region around the current iterate, the radius of which can be adaptively updated \parencite{conn2000trust,yuan2015recent}.

            \paragraph{Scalable Newton} The full Hessian matrix is rarely known explicitly and can be expensive to form, and even when it is, solving for the Newton step costs \(\OO(n^3)\). Thus, practical implementations must be matrix-free, as exemplified by the line of work on inexact Newton \parencite{dembo1982inexact,nocedal-wright}, such as Newton-CG, which computes approximate linear system solutions via the conjugate gradient (CG) algorithm. Recently, \parencite{dussault-orban} proposed a variation of ARC called ARC\textsubscript{q}K, which solves a set of shifted linear systems all at once using the shifted CG-Lanczos method. This incurs a small extra overhead, but allows them to avoid the expensive recomputation normally associated with ARC.

            \paragraph{Saddle-Free Newton} It has long been noted in the literature that the issue of negative eigenvalues may be mitigated by taking the absolute value of the Hessian \parencite{nocedal-wright}. Calling it Saddle-Free Newton (SFN), \parencite{dauphin} popularized this idea for deep learning. They showed promising empirical results and gave trust-region based intuition, avoiding a full \(\OO(n^3)\) eigendecomposition by restricting the update to a small Krylov subspace generated from a random vector. Low-Rank Saddle-Free Newton (LRSFN) \parencite{roseberry} circumvents the implementation issue by using a randomized low-rank approximation to the Hessian with Levenberg--Marquardt regularization. A matrix-free technique given by \parencite{arjovsky} computes the absolute value as the square root of the squared matrix via a specific ODE. Non-Convex Newton \parencite{paternain} replaces sufficiently small eigenvalues with a constant and small amounts of noise added in certain scenarios. This technique allows them to show avoidance of saddle points and global convergence, but is difficult to implement efficiently. The work most closely related to ours is that of \parencite{truong}, which presents New Q-Newton's method. This Newton variant regularizes the Hessian by a gradient term randomly scaled to ensure invertibility, and then applies the matrix absolute value. The authors consider saddle avoidance through the Stable Manifold Theorem and show local quadratic convergence. Global asymptotic convergence via a backtracking linesearch procedure is considered in \parencite{truong2022backtracking}.            
            
            \paragraph{Saddle Avoidance} Cubic Newton guarantees saddle avoidance via sufficient descent away from a second-order stationary point \parencite{cubic-newton}. This stands apart from the approach used by \parencite{lee} and \parencite{panageas} for gradient descent (GD), which established very general almost-sure avoidance of saddle points for GD using the Stable Manifold Theorem (SMT). While unperturbed GD may avoid saddle points, it can still be exponentially slowed down by them \parencite{du2017gradient}. Saddle avoidance for first-order methods via explicit perturbations has also been extensively analyzed. Both \parencite{levy2016power} and \parencite{jin2021nonconvex} use specific random perturbations, while \parencite{allen2018neon2} uses an explicit negative eigenvector. The idea of perturbing directly in the negative eigenspace is used for a Cubic Newton variant in \parencite{agarwal2017finding}. More recent work which leverages the SMT for saddle avoidance of Newton-like dynamical systems is presented in \parencite{inertial-newton}. It is quite possible that an SMT based analysis may be viable for R-SFN. We point out that R-SFN is amenable to a continuous analysis because it is smooth, as opposed to SFN methods which use the absolute value.

            \paragraph{Lanczos Function Approximation} The Lanczos procedure \parencite{lanczos1950iteration} is a well-known Krylov subspace algorithm to tridiagonalize a Hermitian matrix, and is widely used for partial eigendecompositions and matrix function approximation \parencite{chen2024lanczos}. The remarkable performance of Lanczos function approximation (LFA) is only recently being understood, e.g., through near-optimality results for the inverse square root \parencite{amsel2024nearly}. LFA differs from other low-rank eigendecompositions, such as sketching-based methods like \parencite{tropp2017fixed} or generic Krylov-based methods, by using the specific vector involved in the non-linear system as opposed to a random vector (or sketch). The implication of this is that it does not search for a specific eigenspace, e.g., that associated with the largest eigenvalues, as is the case in most Krylov-based eigendecompositions, but instead directly targets the matrix-vector product.
    
    \section{Preliminaries}\label{sec:preliminaries}
    
        Throughout, we use lowercase bold letters to denote vectors (e.g., \(\bm{x}\)), and uppercase bold letters to denote matrices or operators (e.g., \(\bm{X}\)). A parenthetic subscript indicates an iteration count (e.g., \(\bmsu{x}{k}\)). We employ the Euclidean norm, denoted as \(\|\cdot\|\), which, for matrices, induces the spectral norm, i.e., the largest singular value. For symmetric matrices \(\bm{A}\) and \(\bm{B}\), the notation \(\bm{B}\preceq\bm{A}\) indicates that \(\bm{A}-\bm{B}\) is positive semi-definite. To make things somewhat easier to parse we denote the gradient as \(\bm{g}(\bm{x}) = \nabla f(\bm{x})\) with \(\bmsu{g}{k} = \bm{g}(\bmsu{x}{k})\) and Hessian as \(\bm{H}(\bm{x}) = \nabla^2 f(\bm{x})\) with \(\bmsu{H}{k} = \bm{H}(\bmsu{x}{k})\).
        %
        Henceforth, we explicitly denote the modified Hessian employed by R-SFN as
        \begin{equation}\label{eq:quasi-hessian}
            \bmsu{B}{k} := \left(\bmsu{H}{k}^2+\lambda_{(k)}\I\right)^{1/2} ,
        \end{equation}
        which we note is symmetric and simultaneously diagonalizable with the Hessian. Because the Hessian is a real symmetric matrix, it is orthogonally diagonalizable as \(\bmsu{H}{k} = \bmsu{V}{k}\bmsu{\Sigma}{k}\bmsu{V}{k}\T\),
        %
        where \(\bmsu{V}{k}\) is orthonormal, and \(\bmsu{\Sigma}{k}\) is a diagonal matrix consisting of the eigenvalues of \(\bmsu{H}{k}\). We denote these eigenvalues in increasing order as \(\sigmamink{k} := \sigma_{k_1} \leq \sigma_{k_2} \leq \cdots \leq \sigma_{k_n}\).
        %

        \begin{assumption}{Lipschitz Hessian}{lipschitz-hessian}
            The objective function \(f\) has an \(M\)-Lipschitz Hessian, i.e., \(\|\bm{H}(\bm{x}) - \bm{H}(\bm{y})\| \leq M\|\bm{x} - \bm{y}\|\) for all \(\bm{x},\bm{y} \in \R^n\),
            which, through the Fundamental Theorem of Calculus, implies
            \begin{equation}\label{eq:lipschitz-hessian-taylor}
                \|\bm{g}(\bm{x}) - \bm{g}(\bm{y}) - \bm{H}(\bm{y})(\bm{x}-\bm{y})\| \leq \frac{M}{2}\|\bm{x} - \bm{y}\|^2 .
            \end{equation}
        \end{assumption}

        The global condition of \Cref{asm:lipschitz-hessian} is a technical necessity for several of our statements, but, where possible, we work with a local constant instead. For iterates \(\bmsu{x}{k}\) and \(\bmsu{x}{k+1}\), with \(\bmsu{r}{k} = \bmsu{x}{k+1} - \bmsu{x}{k} \neq \bm{0}\), we define the local Hessian Lipschitz constant
        \begin{equation}\label{eq:local-hessian-lipschitz}
            M_{(k)} := \sup_{t\in(0,1]} \frac{\|\bm{H}(\bmsu{x}{k} + t\bmsu{r}{k}) - \bm{H}(\bmsu{x}{k})\|}{t\|\bmsu{r}{k}\|} ,
        \end{equation}
        which satisfies \(M_{(k)} \leq M\) since \(f\) has an \(M\)-Lipschitz Hessian. As we will see later, the implementation of our method does not rely on explicit access to either the local or global constant. One could also relax the global Lipschitz requirement to a neighborhood of the sublevel set \(\{\bm{x} : f(\bm{x}) \leq f(\bmsu{x}{1})\}\). 
        
        Often, for an optimization problem of the form we consider, the goal is to show convergence to the following:

        \begin{definition}{Approximate Second-Order Stationary Point (SOSP)}{sosp}
            For some \(\epsilon,\delta \geq 0\), a point \(\bm{x}_c\in\R^n\) is an \((\epsilon,\delta)\) second-order stationary point of \(f\) if \(\|\bm{g}(\bm{x}_c)\| \leq \epsilon\) and \(-\delta\I \preceq \bm{H}(\bm{x}_c)\). We refer to \(\bm{x}_c\) as an \((\epsilon,\delta)\)-SOSP, or when \(\delta = \OO(\sqrt{\epsilon})\), we say order-\(\epsilon\) SOSP. Taking \(\epsilon,\delta=0\) implies \(\bm{x}_c\) is a critical point where the Hessian is positive semi-definite.
        \end{definition}

        The notion of an \((\epsilon,\delta)\)-SOSP is important since this is what we are often interested in numerically, as we are limited by machine precision and a finite computational budget. A general saddle point is a critical point, i.e., \(\bm{g}(\bm{x}_s) = \bm{0}\), that is not a local minimum or maximum, and thus some saddle points are also second-order stationary points. To distinguish the two, we introduce the following:

        \begin{definition}{Strict Saddle Point}{saddle}
            A strict saddle point \(\bm{x}_s\) of \(f\) is a saddle point where there is at least one direction of negative curvature, so the smallest eigenvalue of \(\bm{H}(\bm{x}_s)\) is strictly less than 0.
        \end{definition}

        If every critical point is either a local minimum or has a direction of negative curvature\footnote{This is a form of the strict saddle property \parencite{ge2015escaping}. Without it, the equivalence can fail, e.g., \(x=0\) for \(f(x)=-x^4\) is an exact second-order stationary point that is not a local minimum.}, then exact second-order stationarity is equivalent to being a local minimum. This holds in particular for the \emph{Morse} class of functions, which are central in differential topology \parencite{milnor1963morse}. Morse functions are open and dense in \(C^2(\mathcal{M})\) for a manifold \(\mathcal{M}\), so a generic\footnote{In the topological sense, which requires the property to hold on a countable intersection of open dense subsets.} \(C^2\) function on \(\mathcal{M}\) is Morse \parencite{hirsch2012differential}.

    \section{Global Convergence}\label{sec:convergence}

        Using the absolute value of the Hessian retains the appropriate\footnote{The appropriate scaling along directions of negative curvature is not well understood.} scaling of Newton's method, but, as seen in \Cref{sec:motivation}, does not by itself guarantee saddle avoidance. A standard argument using the Stable Manifold Theorem \parencite{lee,panageas} would require R-SFN to be injective. While appropriate for gradient descent, for Newton-style methods it need not be true that the associated map is injective. For example, any quadratic under the pure Newton method results in a constant map. We instead show that a suitable perturbation guarantees descent at any point that is not a second-order stationary point, and thus avoids strict saddle points. \Cref{lem:global-unperturbed-descent,lem:gradient-relation} and some of \Cref{thm:approximate-sosp-convergence} are heavily inspired by those of \parencite{mishchenko}.
        
        \subsection{Descent}\label{sec:descent}
            
            We begin by defining the residual associated with the iteration \Cref{eq:rsfn} as follows:
            \begin{equation}\label{eq:residual}
                \bmsu{r}{k} := \bmsu{x}{k+1} - \bmsu{x}{k} = -\eta_{(k)}\bmsu{B}{k}^{-1}\bmsu{g}{k} + \bmsu{\xi}{k} .
            \end{equation}
            Applying the Taylor remainder theorem to the objective \(f\) yields the following inequality:
            \begin{equation}\label{eq:taylor}
                f_{(k+1)} - f_{(k)} \leq \inner{\bmsu{g}{k}}{\bmsu{r}{k}} + \frac{1}{2}\inner{\bmsu{H}{k}\bmsu{r}{k}}{\bmsu{r}{k}} + \frac{M_{(k)}}{6}\|\bmsu{r}{k}\|^3 ,
            \end{equation}
            where we recall that \(M_{(k)}\) is the local Hessian Lipschitz constant for \(\bmsu{x}{k}\) and \(\bmsu{x}{k+1}\). Our analysis centers on manipulating this upper bound to show descent. Necessary assumptions are gathered in \Cref{asm:bounded-updates}. We can observe that the stepsize allows for some slack in how accurately we must estimate the local Hessian Lipschitz constant.
    
            \begin{assumption}{Bounded Updates}{bounded-updates}
                In \Cref{eq:rsfn}, the regularization satisfies
                \begin{equation}\label{eq:regularization}
                    \lambda_{(k)} := \widehat{M}_{(k)}\|\bmsu{g}{k}\|
                \end{equation}
                and \(\eta_{(k)}M_{(k)} \leq \widehat{M}_{(k)}\) for \(\eta_{(k)}\in(0,1]\) strictly bounded away from \(0\). This implies \(\bmsu{B}{k}\) is invertible for \(\bmsu{g}{k} \neq \bm{0}\), and it yields the following lower bound on the regularization:
                \begin{equation}\label{eq:regularization-bound}
                    \eta_{(k)}M_{(k)}\|\bmsu{g}{k}\| \leq \lambda_{(k)} .
                \end{equation}
            \end{assumption}
        
            We now move to \Cref{lem:global-unperturbed-descent}, which makes a global statement about descent. Even though the statement is valid globally, it is not always immediately helpful, since the right-hand side can be zero and no descent occurs if either \(\bmsu{r}{k} = \bm{0}\) or \(\lambda_{(k)} = 0\). It is this second condition that makes the result unusable near a saddle point, since our gradient regularization vanishes there, and necessitates a perturbation in order to guarantee escape.

            \begin{lemma}{Global Unperturbed Descent}{global-unperturbed-descent}
                Under \Cref{asm:lipschitz-hessian,asm:bounded-updates}, and with \(\bmsu{\xi}{k} = \bm{0}\),
                \begin{equation}\label{eq:global-unperturbed-descent}
                    f_{(k+1)} - f_{(k)} \leq -\underbrace{\frac{3\sqrt{3}-1}{6}}_{:=\rho}\sqrt{\lambda_{(k)}}\|\bmsu{r}{k}\|^2 .
                \end{equation}
            \end{lemma}
            \begin{proof}
                 Using \Cref{eq:quasi-hessian,eq:regularization-bound} we obtain the following bound:
                \begin{equation}\label{eq:residual-bound-1}
                    \|\bmsu{r}{k}\| = \|\eta_{(k)}\bmsu{B}{k}^{-1}\bmsu{g}{k}\| \leq \frac{\eta_{(k)}\|\bmsu{g}{k}\|}{\sqrt{\lambda_{(k)}}} \leq \frac{\sqrt{\lambda_{(k)}}}{M_{(k)}} ,
                \end{equation}
                which allows us to upper bound the last term of \Cref{eq:taylor} using \(\|\bmsu{r}{k}\|^3 \leq \frac{\sqrt{\lambda_{(k)}}}{M_{(k)}}\|\bmsu{r}{k}\|^2\). In the first term of \Cref{eq:taylor} we substitute \(\bmsu{g}{k} = -\tfrac{1}{\eta_{(k)}}\bmsu{B}{k}\bmsu{r}{k}\), whereupon combining this with the previous step and rearranging gives the following:
                \begin{equation}\label{eq:global-descent-1}
                    f_{(k+1)} - f_{(k)} \leq \inner{\left(\frac{1}{2}\bmsu{H}{k} + \frac{\sqrt{\lambda_{(k)}}}{6}\I - \frac{1}{\eta_{(k)}}\bmsu{B}{k}\right)\bmsu{r}{k}}{\bmsu{r}{k}} .
                \end{equation}
                Again using \Cref{eq:quasi-hessian}, and since every matrix in the inner product is simultaneously diagonalizable, a quick calculation of the scalar form, which is concave in \(\sigma\), yields the critical point \(\sigma_\star = \tfrac{\eta_{(k)}\sqrt{\lambda_{(k)}}}{\sqrt{4 - \eta_{(k)}^2}}\). Thus,
                \[
                    \frac{1}{2}\bmsu{H}{k} + \frac{\sqrt{\lambda_{(k)}}}{6}\I - \frac{1}{\eta_{(k)}}\bmsu{B}{k} \preceq \left(\frac{1}{6} - \frac{\sqrt{4 - \eta_{(k)}^2}}{2\eta_{(k)}}\right)\sqrt{\lambda_{(k)}}\I \preceq \underbrace{\frac{1-3\sqrt{3}}{6}}_{-\rho}\sqrt{\lambda_{(k)}}\I ,
                \]
                where we note that \(\rho\) is positive. Plugging this into \Cref{eq:global-descent-1} gives \Cref{eq:global-unperturbed-descent}.
            \end{proof}
    
            To address a vanishing gradient near a saddle point, we next consider a local analysis in such a regime. \Cref{lem:local-perturbed-descent} characterizes the behavior of R-SFN under perturbations in the negative eigenspace when the gradient is sufficiently small. Such a statement allows us to guarantee avoidance of strict saddle points, which always have a negative eigenvalue and thus a direction of negative curvature. Any eigenvector with a negative eigenvalue meets the necessary requirements for our perturbation, but we note that given any \(\bmsu{\xi}{k}\), the corresponding \(\mu_{(k)}\) and required sign, as defined below, are computable using a single Hessian-vector product.

            \begin{lemma}{Local Perturbed Descent}{local-perturbed-descent}
                In addition to \Cref{asm:lipschitz-hessian,asm:bounded-updates}, assume \(\bmsu{\xi}{k}\) is a direction such that \(\inner{\bmsu{H}{k}\bmsu{\xi}{k}}{\bmsu{\xi}{k}} \leq 0\), and define
                \begin{equation}\label{eq:mu}
                    \mu_{(k)} := \frac{\inner{\bmsu{H}{k}\bmsu{\xi}{k}}{\bmsu{\xi}{k}}}{\|\bmsu{\xi}{k}\|^2} ,
                \end{equation}
                so \(\sigmamink{k} \leq \mu_{(k)} \leq 0\). Suppose that the magnitude of \(\bmsu{\xi}{k}\) satisfies
                \begin{equation}\label{eq:perturbation-scale}
                    \|\bmsu{\xi}{k}\| = \frac{2\eta_{(k)}|\mu_{(k)}|}{\widehat{M}_{(k)}} ,
                \end{equation}
                and the sign is chosen so \(\inner{\bmsu{g}{k}-\eta_{(k)}\bmsu{H}{k}\bmsu{B}{k}^{-1}\bmsu{g}{k}}{\bmsu{\xi}{k}} \leq 0\), neither of which affect the value of \(\mu_{(k)}\). Then if the gradient is sufficiently small,
                \begin{equation}\label{eq:local-gradient-bound}
                    \|\bmsu{g}{k}\| \leq \frac{|\mu_{(k)}|^2}{36\widehat{M}_{(k)}},
                \end{equation}
                it holds that
                \begin{equation}\label{eq:local-perturbed-descent}
                    f_{(k+1)} - f_{(k)} \leq -\frac{\eta_{(k)}^2|\mu_{(k)}|^3}{4\widehat{M}_{(k)}^2}.
                \end{equation}
            \end{lemma}
            \begin{proof}
                For convenience, let us define \(\bmsu{p}{k} := -\eta_{(k)}\bmsu{B}{k}^{-1}\bmsu{g}{k}\), so that plugging \(\bmsu{r}{k} = \bmsu{p}{k} + \bmsu{\xi}{k}\) into \Cref{eq:taylor} and grouping like terms yields the following:
                \begin{multline}\label{eq:local-descent-1}
                    f_{(k+1)} - f_{(k)} \leq \underbrace{\inner{\bmsu{g}{k} + \bmsu{H}{k}\bmsu{p}{k}}{\bmsu{\xi}{k}}}_{\leq 0} + \underbrace{\inner{\left(\frac{1}{2}\bmsu{H}{k}-\frac{1}{\eta_{(k)}}\bmsu{B}{k}\right)\bmsu{p}{k}}{\bmsu{p}{k}}}_{\leq 0} \\ + \frac{1}{2}\inner{\bmsu{H}{k}\bmsu{\xi}{k}}{\bmsu{\xi}{k}} + \frac{M_{(k)}}{6}\|\bmsu{p}{k} + \bmsu{\xi}{k}\|^3 .
                \end{multline}
                By assumption, the first term is non-positive, and via \Cref{eq:quasi-hessian}, \(\bmsu{B}{k} \succeq |\bmsu{H}{k}| \succeq \bmsu{H}{k}\), which implies the second term is also non-positive, since \(\eta_{(k)}\in(0,1]\). 
                %
                Using \Cref{eq:quasi-hessian} again, observe that in this regime \(\|\bmsu{p}{k} + \bmsu{\xi}{k}\| \leq \tfrac{\eta_{(k)}\|\bmsu{g}{k}\|}{\sqrt{\lambda_{(k)}}} + \|\bmsu{\xi}{k}\|\). Applying this to \Cref{eq:local-descent-1}, dropping the non-positive terms, and using the definition of \(\mu_{(k)}\) we obtain
                \begin{equation}\label{eq:local-descent-3}
                    f_{(k+1)} - f_{(k)} \leq -\frac{|\mu_{(k)}|}{2}\|\bmsu{\xi}{k}\|^2 + \frac{M_{(k)}}{6}\left(\frac{\eta_{(k)}\|\bmsu{g}{k}\|}{\sqrt{\lambda_{(k)}}} + \|\bmsu{\xi}{k}\|\right)^3 .
                \end{equation}
                Since \(\eta_{(k)}\|\bmsu{g}{k}\|/\sqrt{\lambda_{(k)}} = \eta_{(k)}\sqrt{\lambda_{(k)}}/\widehat{M}_{(k)} \leq \eta_{(k)}|\mu_{(k)}|/(6\widehat{M}_{(k)})\) by \Cref{eq:local-gradient-bound},
                substituting this and \Cref{eq:perturbation-scale} into \Cref{eq:local-descent-3}, and with some simplification, yields 
                \begin{equation*}
                    f_{(k+1)} - f_{(k)} \leq \frac{\eta_{(k)}^2}{\widehat{M}_{(k)}^2}\left(-2|\mu_{(k)}|^3 + \frac{\eta_{(k)}M_{(k)}}{6\widehat{M}_{(k)}}\left(\frac{13|\mu_{(k)}|}{6}\right)^3\right)
                    \leq -\frac{1}{4}\frac{\eta_{(k)}^2|\mu_{(k)}|^3}{\widehat{M}_{(k)}^2} ,
                \end{equation*}
                since \Cref{asm:bounded-updates} implies that \(\eta_{(k)}M_{(k)}/\widehat{M}_{(k)} \leq 1\). This is the desired result.
            \end{proof} 
            
            If \(\bmsu{\xi}{k}\) were the eigenvector associated with the smallest algebraic eigenvalue, i.e., \(\bm{v}_1\), then, at a saddle point, our perturbation exactly matches the Cubic Newton step. Importantly, however, observe that any perturbation in the negative eigenspace meeting the necessary conditions still ensures descent, which is a fact we leverage in the subsequent convergence analysis. Recalling the example from \Cref{sec:motivation}, where \(M=0\), we see that \Cref{lem:local-perturbed-descent} yields an infinite step away from the saddle point, which is optimal since the function is unbounded.
            
        \subsection{Stationary Point Convergence \& Rates}\label{sec:convergence-rates}

            The descent results from \Cref{lem:global-unperturbed-descent,lem:local-perturbed-descent} are the core components we require to guarantee convergence of R-SFN to an approximate second-order stationary point. Our analysis uses the fact that the R-SFN algorithm is a descent method, i.e., \(f_{(k+1)} \leq f_{(k)}\) for all \(k\in\N\). When \(\bmsu{\xi}{k}= \bm{0}\), this follows from \Cref{lem:global-unperturbed-descent}, and when \(\bmsu{\xi}{k}\neq \bm{0}\) this follows from \Cref{lem:local-perturbed-descent}. We begin with \Cref{asm:perturbation}, which outlines the necessary requirements for our perturbation.

            \begin{assumption}{Perturbation}{perturbation}
                For some \(\tau \in (0,1]\), \(\sigmamink{k} < 0 \implies \mu_{(k)} \leq \tau\sigmamink{k}\) holds uniformly for a non-zero candidate perturbation,
                %
                %
                so that, since \(\sigmamink{k} \leq \mu_{(k)}\) always holds, \(\mu_{(k)} < 0\) if and only if \(\sigmamink{k} < 0\), in which case \(\tau|\sigmamink{k}| \leq |\mu_{(k)}| \leq |\sigmamink{k}|\). The perturbation \(\bmsu{\xi}{k}\) in the statement of \Cref{lem:local-perturbed-descent} is applied in the algorithm if and only if \(\mu_{(k)} < 0 \) and \Cref{eq:local-gradient-bound} holds; otherwise set \(\bmsu{\xi}{k} = \bm{0}\). When non-zero, assume that the perturbation uniformly satisfies
                \begin{equation}\label{eq:perturbation-2}
                    \|\bmsu{H}{k}\bmsu{\xi}{k}\| \leq C|\mu_{(k)}|\|\bmsu{\xi}{k}\| ,
                \end{equation}
                for some \(C \geq 1\).
            \end{assumption}

            In \Cref{asm:perturbation} we (only) impose that the perturbation be within a constant factor of the optimal perturbation, where the first condition controls this in terms of the eigenvalue and \Cref{eq:perturbation-2} controls this in terms of the eigenvector. These are stronger requirements than are necessary for \Cref{lem:local-perturbed-descent}, essentially requiring the perturbation to be an approximate eigenvector, but will be needed for our global complexity result. Next, we present \Cref{lem:gradient-relation} (proved in \Cref{app:convergence}), which bounds gradient growth between iterations. We remark that \Cref{eq:perturbation-2} is needed specifically to guarantee \Cref{eq:gradient-relation-3}, but the former can be replaced by any assumption that controls gradient growth on perturbed iterations, e.g., a Lipschitz gradient, and thus bounded Hessian eigenvalues.

            \begin{lemma}{Gradient \& Residual Relation}{gradient-relation}
                Suppose that \(\bmsu{B}{k}\), \(\widehat{M}_{(k)}\), and \(\eta_{(k)} = 1\) satisfy \Cref{asm:bounded-updates} and \(\bmsu{\xi}{k}\) satisfies \Cref{asm:perturbation}. If the perturbation is \(\bmsu{\xi}{k} = \bm{0}\), then the following inequalities hold:
                \begin{align}
                    & \sqrt{\lambda_{(k)}}\|\bmsu{r}{k}\| \leq \|\bmsu{g}{k}\| , \label{eq:gradient-relation-1} \\
                    & \|\bmsu{g}{k+1}\| \leq \left(\frac{1}{2}\sqrt{\lambda_{(k)}} + \sqrt{\sigmamink{k}^2 + \lambda_{(k)}} - \sigmamink{k}\right)\|\bmsu{r}{k}\| , \label{eq:gradient-relation-2}
                \end{align}
                and, if the perturbation is \(\bmsu{\xi}{k} \neq \bm{0}\), then the following holds:
                \begin{equation}\label{eq:gradient-relation-3}
                    \|\bmsu{g}{k+1}\| \leq 6C\frac{|\mu_{(k)}|^2}{\widehat{M}_{(k)}}
                \end{equation}
                for the absolute constant \(C\) from \Cref{eq:perturbation-2}.
            \end{lemma}
            
            Now, we turn to our main result, which is formalized in \Cref{thm:approximate-sosp-convergence}. The accuracy of the perturbation does not affect the complexity order, although it does affect the quality of the approximate stationary point via scaling of the negative curvature by \(1/\tau\). This makes sense because we can only detect negative curvature up to that accuracy, but this can be mitigated by tightening the target accuracy, i.e., \(\tau^2\epsilon\). Additionally, our requirement of choosing the regularization based on the global Hessian Lipschitz constant seems strict, but can be relaxed, and is presented in the simplified (global) form only for clarity. We only require a uniform bound of the form \(M \leq \widehat{M}_{(k)} \leq M_u\) for obtaining a uniform bound on the relative decrease.

            \begin{theorem}{Approximate Second-Order Stationary Point Convergence}{approximate-sosp-convergence}
                In addition to \Cref{asm:lipschitz-hessian}, suppose the objective function \(f\) has a finite minimizer, and let \(\bmsu{B}{k}\), \(\widehat{M}_{(k)} = M\), and \(\eta_{(k)} = 1\) satisfy \Cref{asm:bounded-updates} and \(\bmsu{\xi}{k}\) satisfy \Cref{asm:perturbation}. Then the R-SFN iteration \Cref{eq:rsfn} converges to an \(\left(\epsilon, \tfrac{6}{\tau}\sqrt{\epsilon M}\right)\)-SOSP in at most \(\OO(\epsilon^{-3/2})\) iterations.
            \end{theorem}
            \begin{proof}  
                Let \(\epsilon > 0\) be given and define \(k^\star = \min\{k\in\N : \|\bmsu{g}{k}\| \leq \epsilon, -\tfrac{6}{\tau}\sqrt{\epsilon M} \leq \sigmamink{k}\}\) as the first iterate that satisfies the approximate SOSP conditions. Consider the following subsets of iterates, divided according to whether or not a perturbation is added at that iteration
                \[
                    \mathcal{I}_{\text{pert}} := \{k < k^\star : \bmsu{\xi}{k} \neq \bm{0}\} \quad\&\quad \mathcal{I}_{\text{unpert}} := \{k < k^\star : \bmsu{\xi}{k} = \bm{0}\}. 
                \]
                Consider the perturbed iterations, where we know that \(\|\bmsu{g}{k}\| \leq \frac{|\sigmamink{k}|^2}{36 M}\). If \(|\sigmamink{k}| \leq 6\sqrt{\epsilon M}\), we are at an approximate SOSP, since this implies that \(\|\bmsu{g}{k}\| \leq \epsilon\), so \(k < k^\star\) implies \(|\sigmamink{k}| > 6\sqrt{\epsilon M}\). From \Cref{eq:local-perturbed-descent}, we have \(f_{(k)} - f_{(k+1)} > 54\tau^3\epsilon^{3/2}/\sqrt{M}\).
                Summing this functional decrease over iterations and using the fact that all iterations give descent yields
                \[
                    f_{(1)} - f_\star \geq \sum_{k \in \mathcal{I}_{\text{pert}}} f_{(k)} - f_{(k+1)} \geq |\mathcal{I}_{\text{pert}}|\frac{54\tau^3\epsilon^{3/2}}{\sqrt{M}} \implies |\mathcal{I}_{\text{pert}}| = \OO(\epsilon^{-3/2}) .
                \]
                
                Next, consider the unperturbed iterations; rearranging the perturbation conditions, observe that we must have \(\sigmamink{k} > -\frac{6}{\tau}\sqrt{M\|\bmsu{g}{k}\|} = -\frac{6}{\tau}\sqrt{\lambda_{(k)}}\) by \Cref{eq:regularization}.
                This yields two facts. First, if \(\|\bmsu{g}{k}\| \leq \epsilon\), then \(\sigmamink{k} \geq -\tfrac{6}{\tau}\sqrt{\epsilon M}\), which is our desired approximate SOSP condition, so \(\|\bmsu{g}{k}\| > \epsilon\) for \(k\in \mathcal{I}_{\text{unpert}}\). Second, defining \(c := \tfrac{1}{2} + \tfrac{6}{\tau} + \sqrt{1 + 36/\tau^2}\), from \Cref{lem:gradient-relation} we have
                \begin{equation}\label{eq:limit-growth-gradient}
                    \|\bmsu{g}{k+1}\| \overset{\text{\Cref{eq:gradient-relation-2}}}{\leq} c\sqrt{\lambda_{(k)}}\|\bmsu{r}{k}\| \overset{\text{\Cref{eq:gradient-relation-1}}}{\leq} c\|\bmsu{g}{k}\| .
                \end{equation}
                %
                We have shown the number of perturbed iterations is bounded, so a natural next step would be to show the number of unperturbed iterations is bounded. However, iterates might alternate between these states, so careful counting is required.
                Let \(j=1,\ldots,J\) enumerate maximal-length runs of unperturbed iterates\footnote{I.e., consecutive runs are separated by at least one perturbed iterate.}. Denote the length and starting index of each run as \(N_j\) and \(k_j\), respectively.
                Within a run, we further subdivide the iterates into two types based on how the gradient norm changes:
                \begin{align*}
                    & \mathcal{I}_{j} := \{k_j \leq k < k_j + N_j: \|\bmsu{g}{k+1}\| \geq \tfrac{1}{2c}\|\bmsu{g}{k}\|\} ,\; j=1,\ldots,J,  \\
                    & \mathcal{J}_1 := \{1 \leq j \leq J : |\mathcal{I}_j| \geq \tfrac{N_j}{2}\} \quad\&\quad \mathcal{J}_2 := \{1 \leq j \leq J : |\mathcal{I}_j| < \tfrac{N_j}{2}\} .
                \end{align*}
                %
                When the gradient is not decaying sufficiently, we use \Cref{lem:global-unperturbed-descent} to show that the total length of all runs in \(\mathcal{J}_1\) is bounded. To bound the length of all runs in \(\mathcal{J}_2\), we explicitly use the gradient decay along with \Cref{lem:local-perturbed-descent}.

                For \(k\in\mathcal{I}_{j}\) we can write \(\tfrac{1}{2c}\|\bmsu{g}{k}\| \leq \|\bmsu{g}{k+1}\| \leq c\sqrt{\lambda_{(k)}}\|\bmsu{r}{k}\|\).
                %
                %
                Rearranging, this lets us write \(\|\bmsu{r}{k}\| \geq \tfrac{\|\bmsu{g}{k}\|}{2c^2\sqrt{\lambda_{(k)}}}\), which we plug into \Cref{eq:global-unperturbed-descent} to write the following:
                \begin{equation}\label{eq:descent}
                    f_{(k+1)} - f_{(k)} \leq -\rho\sqrt{\lambda_{(k)}}\|\bmsu{r}{k}\|^2 \leq \frac{-\rho\|\bmsu{g}{k}\|^2}{4c^4\sqrt{\lambda_{(k)}}} \overset{\text{\Cref{eq:regularization}}}{=} \frac{-\rho\|\bmsu{g}{k}\|^{3/2}}{4c^4\sqrt{M}} .
                \end{equation}
                Summing \Cref{eq:descent} (again using \(f_{(k)} - f_{(k+1)} \geq 0\) for all \(k \in \N\)) and using \(\|\bmsu{g}{k}\| > \epsilon\) for \(k \in \mathcal{I}_{\text{unpert}}\) yields
                \[
                    f_{(1)} - f_\star \geq \sum_{j\in\mathcal{J}_1} \sum_{k \in \mathcal{I}_j} f_{(k)} - f_{(k+1)} \geq \sum_{j\in\mathcal{J}_1}\frac{N_j}{2}\frac{\rho}{4c^4\sqrt{M}}\epsilon^{3/2} \implies \sum_{j\in\mathcal{J}_1} N_j = \OO(\epsilon^{-3/2}) .
                \]
                %
                
                Now we turn to \(\mathcal{J}_2\) and consider a fixed run.
                By definition, for \(k\notin\mathcal{I}_j\), \(\|\bmsu{g}{k+1}\| < \tfrac{1}{2c}\|\bmsu{g}{k}\|\), and for \(k \in \mathcal{I}_{\text{unpert}}\), via \Cref{eq:limit-growth-gradient}, \(\|\bmsu{g}{k+1}\| \leq c\|\bmsu{g}{k}\|\). Fewer than \(N_j/2\) of the first \(N_j-1\) iterates\footnote{We omit the last iterate since we do not have a lower bound for the gradient at \(k_j + N_j\), because this is either a perturbed iterate or \(k^\star\).} are in \(\mathcal{I}_j\), hence at most \(N_j/2\) contribute a factor \(c\), and at least \(N_j/2-1\) contribute a factor \(\tfrac{1}{2c}\). Since the last iterate in the run is unperturbed and not yet optimal, we can observe that for \(j\in\mathcal{J}_2\)
                \[
                    \epsilon < \|\bmsu{g}{k_j+N_j-1}\| \leq c^{N_j/2}\left(\frac{1}{2c}\right)^{N_j/2-1}\|\bmsu{g}{k_j}\| ,
                \]
                so \(N_j < 2\log_2(2c\|\bmsu{g}{k_j}\|/\epsilon)\). If \(j=1\) this bounds \(N_1 = \OO(\log(1/\epsilon)) = \OO(\epsilon^{-3/2})\). Otherwise the run followed a perturbed iterate, and, from \Cref{eq:gradient-relation-3}, we know it has a bounded initial gradient, yielding
                \begin{align*}
                    N_j \leq 2\log_2\left(\frac{C'|\mu_{(k_{j}-1)}|^2}{M\epsilon}\right) &\leq 2|\mu_{(k_{j}-1)}|^3\left(\frac{C'}{M\epsilon}\right)^{3/2} \\
                    &\overset{\text{\Cref{eq:local-perturbed-descent}}}{\leq} \frac{8C'^{3/2}\sqrt{M}}{\epsilon^{3/2}}(f_{(k_j-1)} - f_{(k_j)}) ,
                \end{align*}
                where we define \(C'=12cC\) and use the simple bound \(\log_2(x) \leq x^{3/2}\) for \(x > 0\).
                Summing up the total length of all runs in \(\mathcal{J}_2\setminus\{1\}\), again using \(f_{(k)} - f_{(k+1)} \geq 0\), yields
                \[
                    \sum_{j\in\mathcal{J}_2\setminus\{1\}} N_j \overset{\text{\Cref{eq:local-perturbed-descent}}}{\leq} \frac{8C'^{3/2}\sqrt{M}}{\epsilon^{3/2}}\sum_{j\in\mathcal{J}_2\setminus\{1\}} f_{(k_j-1)} - f_{(k_j)} \leq \frac{8C'^{3/2}\sqrt{M}}{\epsilon^{3/2}}(f_{(1)} - f_\star) ,
                \]
                which is \(\OO(\epsilon^{-3/2})\).

                Thus, we obtain our desired result: the number of iterations until \(\|\bmsu{g}{k}\| \leq \epsilon\) and \(-\tfrac{6}{\tau}\sqrt{\epsilon M}\I \preceq \bmsu{H}{k}\) is 
                \[
                    |\mathcal{I}_{\text{pert}}| + |\mathcal{I}_{\text{unpert}}| = |\mathcal{I}_{\text{pert}}| + \sum_{j\in\mathcal{J}_1} N_j + \sum_{j\in\mathcal{J}_2} N_j = \OO(\epsilon^{-3/2}) .
                \]
            \end{proof}
            
            Practically, the approximate SOSP convergence result of \Cref{thm:approximate-sosp-convergence} is the most useful, but we can strengthen this to an asymptotic result. This is presented in \Cref{thm:asymptotic-sosp-convergence}, where we relax our regularization and stepsize requirements to uniform bounds, but require an additional technical assumption to ensure unperturbed iterations always guarantee descent when the gradient is non-zero.
            
            \begin{theorem}{Asymptotic Second-Order Stationarity}{asymptotic-sosp-convergence}
                In addition to \Cref{asm:lipschitz-hessian}, suppose the objective function \(f\) is bounded below, and let \(\bmsu{B}{k}\), \(M_\ell \leq \widehat{M}_{(k)} \leq M_u\), and  \(0 < \underline{\eta} \leq \eta_{(k)} \leq 1\) satisfy \Cref{asm:bounded-updates} and \(\bmsu{\xi}{k}\) satisfy \Cref{asm:perturbation}. Additionally, suppose that the gradient \(\bm{g}\) is \(L\)-Lipschitz continuous\footnote{In general, we just need \(\|\bmsu{B}{k}^{-1}\bmsu{g}{k}\| \to 0 \implies \|\bmsu{g}{k}\| \to 0\).}. Then the R-SFN iteration is asymptotically second-order stationary
                \[
                    \|\bmsu{g}{k}\| \to 0 \quad\&\quad \min\{\sigmamink{k},0\} \to 0 .
                \]
            \end{theorem}
            \begin{proof}
                If \(\bmsu{\xi}{k} = \bm{0}\), then from \Cref{lem:global-unperturbed-descent} and using the lower bound on the stepsize, we have that
                \begin{equation}\label{eq:asymptotic-descent-nopert}
                    f_{(k+1)} - f_{(k)} \leq -\rho\sqrt{\lambda_{(k)}}\|\bmsu{r}{k}\|^2 \leq - \rho\underline{\eta}^2\sqrt{\lambda_{(k)}}\|\bmsu{B}{k}^{-1}\bmsu{g}{k}\|^2 .
                \end{equation}
                Alternatively, if \(\bmsu{\xi}{k} \neq \bm{0}\), from \Cref{lem:local-perturbed-descent} and the uniform bounds on both \(\eta_{(k)}\) and \(\widehat{M}_{(k)}\), we have
                \[
                    f_{(k+1)} - f_{(k)} \leq -\frac{\eta_{(k)}^2|\tau\sigmamink{k}|^3}{4\widehat{M}_{(k)}^2} \leq -\frac{\underline{\eta}^2|\tau\sigmamink{k}|^3}{4M_u^2} .
                \]
                In either case, \(f_{(k+1)} - f_{(k)} \leq 0\); therefore, \(\{f_{(k)}\}\) is monotonically decreasing, and the fact that it is bounded below ensures \(f_{(k+1)} - f_{(k)} \to 0\). Similar to the proof of \Cref{thm:approximate-sosp-convergence} we consider two subsequences indexed by
                \[
                    \mathcal{I}_{\text{pert}} := \{k\in\N : \bmsu{\xi}{k} \neq \bm{0}\} \quad\&\quad \mathcal{I}_{\text{unpert}} := \{k\in\N : \bmsu{\xi}{k} = \bm{0}\} . 
                \]
                For \(k\in\mathcal{I}_{\text{pert}}\), \(\frac{\underline{\eta}^2|\tau\sigmamink{k}|^3}{4M_u^2} \leq f_{(k)} -f_{(k+1)} \to 0\) hence \(\sigmamink{k}\to 0\) along \(\mathcal{I}_{\text{pert}}\). Furthermore, since the perturbation is only applied when
                \[
                    \|\bmsu{g}{k}\| \leq \frac{|\mu_{(k)}|^2}{36\widehat{M}_{(k)}} \leq \frac{|\sigmamink{k}|^2}{36M_\ell} ,
                \]
                then \(\|\bmsu{g}{k}\| \to 0\) along \(\mathcal{I}_{\text{pert}}\). For \(k\in\mathcal{I}_{\text{unpert}}\), under the Lipschitz gradient assumption, \(\|\bm{H}\|\leq L\) \cite{nocedal-wright,boyd-vandenberghe}, so
                \[
                    \sqrt{\lambda_{(k)}}\|\bmsu{B}{k}^{-1}\bmsu{g}{k}\|^2 \geq \sqrt{\lambda_{(k)}}\frac{\|\bmsu{g}{k}\|^2}{L^2 + \lambda_{(k)}} \geq \frac{\sqrt{M_\ell}}{L^2 + M_u\|\bmsu{g}{k}\|} \|\bmsu{g}{k}\|^{5/2} .
                \]
                Putting this into the negative of \Cref{eq:asymptotic-descent-nopert} yields
                \[
                    \rho\underline{\eta}^2\frac{\sqrt{M_\ell}}{L^2 + M_u\|\bmsu{g}{k}\|} \|\bmsu{g}{k}\|^{5/2} \leq f_{(k)} - f_{(k+1)} \to 0 .
                \]
                Therefore, \(\|\bmsu{g}{k}\| \to 0\), and since eventually the gradient will be small enough that any negative eigenvalue will trigger the perturbation, this also implies that \(\min\{\sigmamink{k},0\} \to 0\).
            \end{proof}
            
            One of the central properties of many Newton-type methods is their fast local convergence. \Cref{thm:quadratic-conv} shows that R-SFN inherits this property, namely, local quadratic convergence. Our proof, which can be found in \Cref{app:convergence}, is straightforward using \Cref{lem:gradient-relation}. Similar to \Cref{thm:approximate-sosp-convergence}, the requirement on the estimated Hessian Lipschitz constant can be relaxed to \(M \leq \widehat{M}_{(k)} \leq M_u\) while maintaining the stated result. The more general class of superlinear convergence is characterized by the inequality \(\|\bmsu{g}{k+1}\| \leq c\|\bmsu{g}{k}\|^\alpha\), where \(c>0\) is a constant and the exponent \(\alpha>1\) determines the exact rate. For example, Cubic Newton \parencite{cubic-newton} and the convex damped Newton of \parencite{hanzely} also have \(\alpha=2\). Surprisingly, as a result of how our regularized quasi-Hessian is constructed with the regularization inside the square root, we actually improve upon the convex Regularized Newton of \parencite{mishchenko}, which only has \(\alpha=3/2\).

            \begin{theorem}{Local Quadratic Convergence}{quadratic-conv}
                In addition to \Cref{asm:lipschitz-hessian}, let \(\bmsu{B}{k}\) satisfy \Cref{asm:bounded-updates} with \(\widehat{M}_{(k)} = M\) and \(\eta_{(k)} = 1\). Suppose that \(\bmsu{x}{k} \to \bm{x}_\star\), a strict second-order stationary point, i.e., where \(\bm{0} \prec \bm{H}(\bm{x}_\star)\). Then there exists a region around \(\bm{x}_\star\) where the gradient norm decays quadratically, i.e., \(\|\bmsu{g}{k+1}\| \leq \OO(\|\bmsu{g}{k}\|^{2})\).
                %
            \end{theorem}
    
    \section{Efficient Computation}\label{sec:computation}
    
        As discussed in \Cref{sec:intro}, a major issue with Newton-type methods lies in their implementation, which is often the barrier to their practical use. For R-SFN, the problems are only exacerbated, since computing an update requires working with a non-linear matrix function. Performing a full eigendecomposition of the Hessian (\Cref{rmk:eigen-sign-simplification}) quickly becomes overwhelmingly expensive due to its \(\OO(n^3)\) cost. An alternative approach is to use the contour integral representation of matrix functions \parencite{higham}. However, we instead choose to use the classic Lanczos function approximation (LFA) \parencite{chen2024lanczos}.

        \begin{remark}{}{eigen-sign-simplification}
            If computing the R-SFN update via a full eigendecomposition, then the explicit eigenvector associated with the smallest algebraic eigenvalue, \(\bm{v}_1\), can be used as the perturbation for \Cref{lem:local-perturbed-descent}, whereupon the sign calculation simplifies as follows:
            \begin{equation}\label{eq:eigen-sign-simplification}
                \sign\left(\inner{\bmsu{g}{k}-\eta_{(k)}\bmsu{H}{k}\bmsu{B}{k}^{-1}\bmsu{g}{k}}{\bm{v}_1}\right)
                = \sign\left(\bm{v}_1\T\bmsu{g}{k}\right) ,
            \end{equation}
            since \(\bm{v}_1\) is an eigenvector of \(\bmsu{H}{k}\bmsu{B}{k}^{-1}\) with eigenvalue \(\sigmamink{k}/\sqrt{\sigmamink{k}^2+\lambda_{(k)}} < 1\) and \(\eta_{(k)} \leq 1\).
        \end{remark}

        For a suitable function \(\varphi\), given a Hermitian matrix \(\bm{Z}\) and vector \(\bm{\omega}\), LFA is a simple algorithm that efficiently approximates \(\varphi(\bm{Z})\bm{\omega}\) using the order-\(m\) Krylov subspace \(\mathcal{K}_m(\bm{Z},\bm{\omega}) = \text{span}\{\bm{\omega},\bm{Z}\bm{\omega},\ldots,\bm{Z}^{m-1}\bm{\omega}\}\).
        %
        %
        The Lanczos process constructs an orthonormal basis \(\bm{Q}_m\) for \(\mathcal{K}_m(\bm{Z},\bm{\omega})\) and yields \(\bm{Z}\bm{Q}_m = \bm{Q}_{m}\bm{T}_{m} + \beta_{m+1}\bm{q}_{m+1}\bm{e}_m\T\),
        %
        %
        for a unit vector \(\bm{q}_{m+1}\), where \(\bm{T}_m\) is a tridiagonal matrix of size \(m\times m\). We remark that when \(\bm{Z}\) is in fact real and symmetric, all outputs, e.g., \(\bm{Q}_m\) and \(\bm{T}_m\), are real. The LFA procedure computes the following:
        \begin{equation}\label{eq:lfa}
            \operatorname{lfa}_m(\varphi,\bm{Z},\bm{\omega}) := \bm{Q}_m\varphi(\bm{T}_m)\bm{Q}_m\T\bm{\omega} .
        \end{equation}
        In exact arithmetic, the Lanczos three-term recurrence guarantees that \(\bm{Q}_m\) is orthonormal, and since the first column of \(\bm{Q}_m\) is exactly \(\bm{\omega}/\|\bm{\omega}\|\), this yields the equality \(\operatorname{lfa}_m(\varphi,\bm{Z},\bm{\omega}) = \|\bm{\omega}\|\bm{Q}_m\varphi(\bm{T}_m)\bm{e}_1\). In practice, with finite precision computations, the behavior is more complicated, and orthogonality can be quickly lost. Typically, some amount of partial reorthogonalization, e.g., against the last few vectors, is employed, but we also take direct advantage of this simplification in computing the result. With \Cref{eq:lfa}, the task is not entirely finished, as we must still compute \(\varphi(\bm{T}_m)\), but this is significantly cheaper thanks to its tridiagonal structure. In particular, we can now employ a full eigendecomposition at only an \(\OO(m^2)\) cost after \(\OO(m)\) matrix-vector products. 
        
        
        To analyze the approximation quality of LFA, we turn to a result from \parencite{chen2022error}, which quantifies the overall error incurred by LFA for an arbitrary function. We specialize to R-SFN by defining the following scalar function:
        \begin{equation}\label{eq:scalar-rsfn}
            \varphi_\lambda(z) = (z^2+\lambda)^{-1/2} .
        \end{equation}
        \Cref{thm:rsfn-error} then provides an upper bound on the approximation error in computing the R-SFN update (proof in \Cref{app:lfa}). The pre-factor in \Cref{eq:rsfn-approximation-error} grows very slowly, behaving, in fact, logarithmically\footnote{For example, the value at \(\kappa=10^6\) is about 9.2 and at \(\kappa=10^{16}\) is about 23.9}. It diverges as \(\lambda \to 0\), but knowledge of the conditioning near a critical point is necessary for a more refined bound. Ultimately, we see that the R-SFN update can be computed to essentially the same accuracy as the associated linear system (i.e., \(\varphi(z)=1/z\)) for the same number of Lanczos iterations \(m\). Intuitively, this makes sense, as \Cref{eq:scalar-rsfn} behaves like a regularized inverse.
        
        \begin{theorem}{R-SFN Approximation Error}{rsfn-error}
            Let \(\bm{Z}\) be a Hermitian matrix with \(0 \notin \Lambda(\bm{Z}) \cup \Lambda(\bm{T}_m)\), where \(\Lambda(\cdot)\) denotes the spectrum, and define \(\kappa := \|\bm{Z}\|\lambda^{-1/2}\). Then the error in an order-\(m\) LFA approximation to the solution of the non-linear system for \Cref{eq:scalar-rsfn} has asymptotic behavior
            \begin{equation}\label{eq:rsfn-asymptotic-error}
                \|\varphi_\lambda(\bm{Z})\bm{\omega}-\operatorname{lfa}_m(\varphi_\lambda,\bm{Z},\bm{\omega})\| \lesssim \kappa\sqrt{\frac{2}{\pi m}}\left(\frac{\kappa^2}{1+\kappa^2}\right)^{m/2}\|\operatorname{err}_m(\bm{Z},\bm{\omega})\| ,
            \end{equation}
            as \(m\to\infty\) for fixed \(\kappa\). Moreover, for all \(m \geq 1\)
            \begin{equation}\label{eq:rsfn-approximation-error}
                \|\varphi_\lambda(\bm{Z})\bm{\omega}-\operatorname{lfa}_m(\varphi_\lambda,\bm{Z},\bm{\omega})\| \leq \frac{2\kappa\sinh^{-1}(\kappa)}{\pi\sqrt{1+\kappa^2}}\|\operatorname{err}_m(\bm{Z},\bm{\omega})\| ,
            \end{equation}
            where \(\operatorname{err}_m(\bm{Z},\bm{\omega}) := \bm{Z}^{-1}\bm{\omega} - \bm{Q}_m\bm{T}_m^{-1}\bm{Q}_m\T\bm{\omega}\) is the error in computing \(\bm{Z}^{-1}\bm{\omega}\) via order-\(m\) Lanczos.
        \end{theorem}

        Our bound is of theoretical interest, but is less practically useful because we cannot easily compute \(\operatorname{err}_m(\bm{Z},\bm{\omega})\). However, adaptivity in the Krylov depth \(m\) is desirable to avoid unnecessary computation.
        The linear system residual can be computed \emph{a posteriori} as
        \begin{equation}\label{eq:lin-sys-residual}
            \bm{r} = -\|\bm{\omega}\|\beta_{m+1}\bm{e}_m\T\bm{T}_m^{-1}\bm{e}_1\bm{q}_{m+1} ,
        \end{equation}
        which is a well-known result, e.g., \parencite{saad2003iterative}. This can be used in combination with spectral information to yield the \emph{a posteriori} error bound \(\|\operatorname{err}_m(\bm{Z},\bm{\omega})\| \leq \|\bm{Z}^{-1}\|\cdot\|\bm{r}\|\).
        Using \Cref{eq:lin-sys-residual} as a cheap proxy for the linear system error, and assuming the pre-factor in \Cref{thm:rsfn-error} is close to 1, this provides a proxy for the R-SFN error, and hence \emph{a posteriori} feedback for when \(m\) should be increased or decreased. Unfortunately, this process does not take into account the impact of the regularization. Intuitively, as \(\lambda \to \infty\), we expect the R-SFN residual to go to zero, which is not captured by the standard linear system residual. Lacking an exact form of the residual we instead use the following heuristic:
        \begin{equation}\label{eq:rsfn-residual}
            \bm{r} = -\|\bm{\omega}\|\beta_{m+1}\bm{e}_m\T\varphi_\lambda(\bm{T}_m)\bm{e}_1\bm{q}_{m+1} .
        \end{equation}

        In addition to function approximation, an approximate form of the ideal perturbation from \Cref{thm:approximate-sosp-convergence} can be computed from the Lanczos decomposition and subsequent eigendecomposition of the tridiagonal matrix. Let us denote the eigendecomposition of \(\bm{T}_m\) as \(\bm{T}_m = \widehat{\bm{V}}_m\widehat{\bm{\Sigma}}_m\widehat{\bm{V}}_m\T\), where we assume that the eigenvalues of \(\widehat{\bm{\Sigma}}_m\) are ordered as \(\hatsigmamin := \hat{\sigma}_1 \leq \hat{\sigma}_2 \leq \cdots \leq \hat{\sigma}_m\). It is well-known that \(\bm{Q}_m\widehat{\bm{V}}_m\) and \(\widehat{\bm{\Sigma}}_m\), referred to as Ritz vectors and Ritz values, approximate the eigenvectors and eigenvalues of \(\bm{Z}\), respectively \parencite{saad2011numerical,saad1980rates,kato1949upper,temple1952accuracy}. This is the underlying fact leveraged by Krylov-based eigendecompositions. Crucially, Ritz values approximate eigenvalues from the interior, which means that a negative Ritz value always implies a negative eigenvalue.

        With this perspective, we can use the Ritz information as a stand-in for the exact eigenvalues and eigenvectors, recalling that \Cref{lem:local-perturbed-descent} did not require an exact negative eigenvector.
        We recognize that this inherently introduces some error, if only because an order-\(m\) Lanczos decomposition may not recover all relevant negative eigenspace information. Remarkably, in \Cref{lem:lanczos-perturbation}, we see that the perturbation induced by the Ritz vector associated with the smallest algebraic Ritz value can be computed with information available from LFA at no extra cost.
        
        \begin{lemma}{Lanczos Perturbation}{lanczos-perturbation}
            Define the approximate R-SFN update computed via \Cref{eq:lfa} as \(\bmsu{p}{k} := -\eta_{(k)}\operatorname{lfa}_m(\varphi_\lambda,\bmsu{H}{k},\bmsu{g}{k})\). Then using a perturbation proportional to the first Ritz vector yields \(\mu_{(k)} = \hatsigmamin\) and (when the appropriate conditions are met) the non-zero perturbation can be computed as
            \begin{equation}\label{eq:lanczos-perturbation}
                \bmsu{\xi}{k} = -\sign\left(\hat{v}_{1,1}\right)\frac{2\eta_{(k)}|\hatsigmamin|}{\widehat{M}_{(k)}}\bm{Q}_m\hat{\bm{v}}_1 .
            \end{equation}
        \end{lemma}
        \begin{proof}
            The first Ritz vector is exactly \(\bm{Q}_m\hat{\bm{v}}_1\), so the perturbation from \Cref{lem:local-perturbed-descent} is given as follows:
            \[
                \bmsu{\xi}{k} = -\sign\left(\inner{\bmsu{g}{k} + \bmsu{H}{k}\bmsu{p}{k}}{\bm{Q}_m\hat{\bm{v}}_1}\right)\frac{2\eta_{(k)}|\mu_{(k)}|}{\widehat{M}_{(k)}}\bm{Q}_m\hat{\bm{v}}_1 .
            \]
            Next, we have \(\mu_{(k)} = \inner{\bmsu{H}{k}\bm{Q}_m\hat{\bm{v}}_1}{\bm{Q}_m\hat{\bm{v}}_1} = \hat{\bm{v}}_1\T\bm{Q}_m\T\bmsu{H}{k}\bm{Q}_m\hat{\bm{v}}_1 = \hatsigmamin\), using the fact that \(\bm{Q}_m\) tridiagonalizes \(\bmsu{H}{k}\). Since the first column of \(\bm{Q}_m\) is the normalized gradient, \(\inner{\bm{Q}_m\hat{\bm{v}}_1}{\bmsu{g}{k}} = \|\bmsu{g}{k}\|\hat{v}_{1,1}\). Using \Cref{eq:lfa}, we obtain
            \[
                \inner{\bmsu{H}{k}\bmsu{p}{k}}{\bm{Q}_m\hat{\bm{v}}_1} = -\eta_{(k)}\|\bmsu{g}{k}\|\hat{\bm{v}}_1\T\bm{Q}_m\T\bmsu{H}{k}\bm{Q}_m\varphi_\lambda(\bm{T}_m)\bm{e}_1 = -\|\bmsu{g}{k}\|\frac{\eta_{(k)}\hatsigmamin}{\sqrt{\hatsigmamin^2 + \lambda_{(k)}}}\hat{v}_{1,1} .
            \]
            This yields
            \[
                \inner{\bmsu{g}{k} + \bmsu{H}{k}\bmsu{p}{k}}{\bm{Q}_m\hat{\bm{v}}_1} = \|\bmsu{g}{k}\|\hat{v}_{1,1}\left(1 - \frac{\eta_{(k)}\hatsigmamin}{\sqrt{\hatsigmamin^2 + \lambda_{(k)}}}\right) ,
            \]
            which has the sign of \(\hat{v}_{1,1}\) since \(\eta_{(k)} \leq 1\) and \(\lambda_{(k)} > 0\).
        \end{proof}

        \begin{remark}{}{lfa-stopping-criterion}
            Ritz values as approximate eigenvalues can also aid our method via a curvature-aware stopping criterion. Since a negative Ritz value implies a negative eigenvalue, one can (sometimes) avoid the possibility of converging to a point with small gradient norm where there is still large enough negative curvature to exploit. 
        \end{remark}

        Putting this all together, we present an efficient algorithm for computing the R-SFN search direction in \Cref{alg:rsfn-update}. Note that this leaves out a number of important parameters which are not central to the overall presentation, but full details are available at our open-source implementation \cite{paper-repo}, and estimation of parameters like \(\widehat{M}_{(k)}\) is discussed in \Cref{sec:linesearch}. In the Krylov solver, we omit tolerances, run-time limits, and iteration limits.
        The norm of the residual \(\|\bm{r}\|\) can be used to increase or decrease the Krylov depth \(m\) based on specified tolerances. If desired, the updated depth may be used to recompute the search direction, or it may simply be used for computing the next iterate.

        \begin{algorithm}[tbp]
            \caption{\small R-SFN (LFA) Search Direction}\label{alg:rsfn-update}
            \KwIn{Objective function \(f\), Iterate \(\bm{x}\), Local Hessian Lipschitz estimate \(\widehat{M}\), Krylov depth \(m\)}
            \(\bm{g} \gets \nabla f(\bm{x})\)\;
            \(\bm{H} \gets \nabla^2 f(\bm{x})\)\tcp*{Could be matrix-free operator}
            \(\lambda = \widehat{M}\|\bm{g}\|\)\tcp*{Regularization}
            \(\bm{Q}_m,\bm{T}_m,\beta_{m+1} \gets \text{Lanczos}(\bm{H}, \bm{g}, m)\)\;
            \(\widehat{\bm{V}},\widehat{\bm{\Sigma}} \gets \text{Eigen}(\bm{T}_m)\)\tcp*{Symmetric tridiagonal eigensolve}
            \(\bm{p} = -\|\bm{g}\|\bm{Q}_m\widehat{\bm{V}}\varphi_\lambda(\widehat{\bm{\Sigma}})\widehat{\bm{V}}\T\bm{e}_1\)\tcp*{\Cref{eq:scalar-rsfn}}
            \(\bm{r} = -\|\bm{g}\|\beta_{m+1}\bm{e}_m\T\widehat{\bm{V}}\varphi_\lambda(\widehat{\bm{\Sigma}})\widehat{\bm{V}}\T\bm{e}_1\bm{q}_{m+1}\)\tcp*{\Cref{eq:rsfn-residual}}
            \uIf{\(\hatsigmamin < 0\) \& \(36\lambda \leq \hatsigmamin^2\)}{
                \(\bm{\xi} = -\sign(\hat{v}_{1,1})\frac{2|\hatsigmamin|}{\widehat{M}}\bm{Q}_m\hat{\bm{v}}_1\)\tcp*{\Cref{lem:lanczos-perturbation}}
                \(\delta_f = -\frac{|\hatsigmamin|^3}{4\widehat{M}^2}\)\tcp*{Expected descent from \Cref{lem:local-perturbed-descent}}
            }
            \Else{
                \(\bm{\xi} = \bm{0}\)\;
                \(\delta_f = -\rho\sqrt{\lambda}\|\bm{p}\|^2\)\tcp*{Expected descent from \Cref{lem:global-unperturbed-descent}}
            }
            \(\bm{s} = \bm{p} + \bm{\xi}\)\;
            \Return \(\bm{s}\), \(\bm{r}\), \(\hatsigmamin\), \(\delta_f\)\;
        \end{algorithm}

        \begin{remark}{}{lfa-reuse}
            Much of the computation in \Cref{alg:rsfn-update}, e.g., the entire Lanczos decomposition, can be reused if one wanted to compute a new search direction for a different value of \(\widehat{M}\). It is also worth noting that the search direction computed in \Cref{alg:rsfn-update} is always a descent direction regardless of the quality of the LFA approximation since \(\varphi_\lambda(\cdot)\) is always positive definite.
        \end{remark}
    
        The main computational cost in \Cref{alg:rsfn-update} comes from the Lanczos process, and in particular, from the associated Hessian-vector products used to form the Krylov subspace\footnote{Although the inner products can dominate if the Hessian-vector products are cheap, e.g., for a sufficiently sparse Hessian.}. When the operator is constructed using automatic differentiation (AD), each application of the Hessian requires two passes through the function using some combination of forward and reverse mode. Regardless of the details of the AD, the result is an \(\OO(m)\) dependence of the algorithm on the size of the Krylov subspace.

        \begin{remark}{}{lfa-failure}
            In the event that the gradient is orthogonal to the negative eigenspace of the Hessian, LFA cannot recover any information, i.e., Ritz values or vectors, in that subspace. In other words, a scenario similar to the one observed in \Cref{sec:motivation} is possible. However, one can conjecture that the combination of inexactness within LFA or due to floating point arithmetic coupled with the fact that this subspace has measure zero makes this scenario unlikely.
        \end{remark}
        
        \subsection{Linesearch}\label{sec:linesearch}
        
            In practice, it is unlikely that one has knowledge of or the ability to exactly compute a global or local Hessian Lipschitz constant. However, for a fixed \(\widehat{M}_{(k)}\) and \(\eta_{(k)}\), a given search direction can be evaluated based on the descent condition from \Cref{lem:global-unperturbed-descent} \Cref{eq:global-unperturbed-descent} or \Cref{lem:local-perturbed-descent} \Cref{eq:local-perturbed-descent}, thus motivating a linesearch strategy. One option\footnote{This is the procedure proposed for Regularized Newton in \parencite{mishchenko}.} is to fix \(\eta_{(k)}=1\) and iteratively increase the estimate until \(\widehat{M}_{(k)} \geq M_{(k)}\). The alternative option, given a fixed estimate \(\widehat{M}_{(k)}\), is to iteratively decrease the stepsize until \(\eta_{(k)}M_{(k)} \leq \widehat{M}_{(k)}\), and then update the estimate after the fact. Such a stepsize-based linesearch is also more desirable if the numerical implementation of the R-SFN search direction is not amenable to updating the regularization term without recomputation. In \Cref{alg:linesearch} we present a general linesearch algorithm that captures both extremes and allows us to interpolate between them. We stress that, practically, the "SearchDirection" function is a closure generated within \Cref{alg:rsfn-update} which reuses the Lanczos computation and eigendecomposition.

            \begin{algorithm}[tbp]
                \caption{\small R-SFN Linesearch}\label{alg:linesearch}
                \KwIn{Iterate \(\bmsu{x}{k}\), Local Hessian Lipschitz estimate \(\widehat{M}_{(k)}\), \(\gamma_+ > 1\), \(\gamma_-\in(0,1)\), \(\alpha_-\in(0,1)\), \(\underline{\eta}\in(0,1]\)}
                \(\eta = 1\)\;
                \(\bm{s}, \delta_f \gets \text{SearchDirection}(\widehat{M}_{(k)})\)\tcp*{\Cref{alg:rsfn-update}}
                \While{\(f(\bmsu{x}{k} + \eta\bm{s}) - f(\bmsu{x}{k}) > \eta^2\delta_f\)\tcp*[f]{Check descent condition}}{
                    \(\eta = \alpha_-\eta\)\tcp*{Decrease stepsize}

                    \If{\(\eta < \underline{\eta}\)}{
                        \(\widehat{M}_{(k)} = \gamma_+ \widehat{M}_{(k)}\)\tcp*{Increase Hessian Lipschitz estimate}
                        \(\eta = 1\)\tcp*{Reset stepsize}
                        \(\bm{s}, \delta_f \gets \text{SearchDirection}(\widehat{M}_{(k)})\)\tcp*{\Cref{alg:rsfn-update}}
                    }
                }
                \uIf{\(\eta=1\)}{
                    \(\widehat{M}_{(k+1)} = \gamma_-\widehat{M}_{(k)}\)\tcp*{Decrease Hessian Lipschitz estimate}
                }
               \Else{
                     \(\widehat{M}_{(k+1)} = \widehat{M}_{(k)} / \eta\)\tcp*{Increase Hessian Lipschitz estimate}
                }
                \KwRet{\(\bm{s}\), \(\eta\), \(\widehat{M}_{(k+1)}\)}
            \end{algorithm}

            In \Cref{thm:linesearch}, we see that \Cref{alg:linesearch} exits after a finite number of iterations. We simply count the number of iterations until the bound \(\eta_{(k)}M_{(k)} \leq \widehat{M}_{(k)}\) is satisfied, although this is likely to be quite pessimistic for two reasons. First, we use the global Hessian Lipschitz constant as an upper bound for any local Hessian Lipschitz constant since \(M_{(k)} \leq M\) for all \(k\). This results in a stronger condition for \Cref{asm:bounded-updates} and more potential iterations. Second, our bound is derived simply as the product of the total number of possible regularization levels with the total number of stepsize decreases at each level. In practice, it is likely that the linesearch will satisfy the descent condition without saturating this bound.

            \begin{theorem}{Linesearch Exits}{linesearch}
                Given an initial estimate \(\widehat{M}_{(k)} > 0\) and minimum stepsize \(\underline{\eta} \in (0,1]\), with \(\gamma_+>1\) and \(\alpha_- \in (0,1)\), define \(N := \left\lfloor\log(\underline{\eta})/\log(\alpha_-)\right\rfloor\). Then \Cref{alg:linesearch} exits ensuring the descent of \Cref{lem:global-unperturbed-descent,lem:local-perturbed-descent} in at most
                \begin{equation}
                    \underbrace{\left(1 + \max\left\{0, \left\lceil\frac{N\log(\alpha_-) + \log(M) - \log(\widehat{M}_{(k)})}{\log(\gamma_+)}\right\rceil\right\}\right)}_{\text{Increasing regularization}}\underbrace{\left(1 + N\right)}_{\text{Decreasing stepsize}} 
                \end{equation}
                iterations.
            \end{theorem}
            
            We can also estimate the local Hessian Lipschitz constant at \(\bmsu{x}{k}\) via \Cref{eq:lipschitz-hessian-taylor} to obtain
            \begin{equation}\label{eq:M-estimate}
                M_{(k)} \approx 2\cdot\frac{\|\bm{g}(\bmsu{x}{k}+\bm{\zeta}) - \bm{g}(\bmsu{x}{k}) - \bm{H}(\bmsu{x}{k})\bm{\zeta}\|}{\|\bm{\zeta}\|^2} ,
            \end{equation}
            where \(\bm{\zeta}\) is some small perturbation. Such an estimate is relatively cheap to compute, as it only requires one extra gradient and Hessian-vector evaluation. At the cost of extra Hessian-vector products, one could also sample several directions \(\bm{\zeta}\), repeat this computation, and aggregate the resulting estimates, e.g., by averaging or taking the maximum. The downside here is that it may be a bad estimate for \(M_{(k)}\) since \(\bm{\zeta}\) is a random direction.

    \section{Numerical Experiments}\label{sec:experiments}
    
        Our experiments were conducted in the Julia programming language and are available in \cite{paper-repo}. Our algorithms, including R-SFN, are available via the \emph{QuasiNewton.jl} package \cite{quasinewton}.
        We estimate \(\widehat{M}_{(1)}\) according to \Cref{eq:M-estimate}, taking the average of \(\log_2(n)\) samples, and use hyperparameters \(\gamma_+ = 10\), \(\gamma_-=0.25\), \(\alpha_-=0.5\), and \(\underline{\eta}=2^{-5}\). Our initial Krylov subspace depth is set to \(m=2\). When \(\widehat{M}_{(1)}=0\), this recovers SFN, and we employ a standard backtracking Armijo linesearch, which we also use for Newton's method. For small enough problems, e.g., those with fewer than 100 dimensions, one can compute the R-SFN update from the full eigendecomposition. We do not do this by default, since we are focused on larger-scale problems, and because this results in a fairer comparison to ARC. Unless otherwise stated, R-SFN uses the explicit perturbation from \Cref{lem:local-perturbed-descent} and the curvature-aware stopping criterion discussed in \Cref{rmk:lfa-stopping-criterion}.

        \Cref{fig:intro} in \Cref{sec:intro} considers the minimization of two standard non-convex optimization benchmarks, namely the Michalewicz\footnote{The power of the sine term can be \(2p\) for integer \(p\), but we use a standard value of \(p=10\).} \(f_{\text{M}}\) and Styblinski-Tang \(f_{\text{ST}}\) functions, given below for arbitrary dimension \(n\)
        \[
            f_{\text{M}}(\bm{x}) = -\sum_{i=1}^n \sin\left(x_i\right)\sin^{20}\left(\frac{ix_i^2}{\pi}\right) \quad\&\quad f_{\text{ST}}(\bm{x}) = \frac{1}{2}\sum_{i=1}^n x_i^4 - 16x_i^2 + 5x_i .
        \]
        The Michalewicz function has \(n!\) local minima and we sample \(\bmsu{x}{1}\in[0,\pi]^n\) uniformly at random. The Styblinski-Tang function has a unique global minimum of approximately \(-39n\) and we sample \(\bmsu{x}{1}\) from a standard Gaussian ensemble centered at \(\bm{0}\). We then execute 50 runs from different initializations, with each sample fixed across all methods, and report the median with interquartile range. We use a matrix-free operator for Hessian-vector products generated via mixed forward-over-reverse AD. On the Styblinski-Tang problem, Newton's method declares convergence, with a sufficiently small gradient norm, but we can clearly see that it is far from the global minimum.
        
\begin{figure}[tbp]
            \centering
            \includegraphics[width=0.49\linewidth]{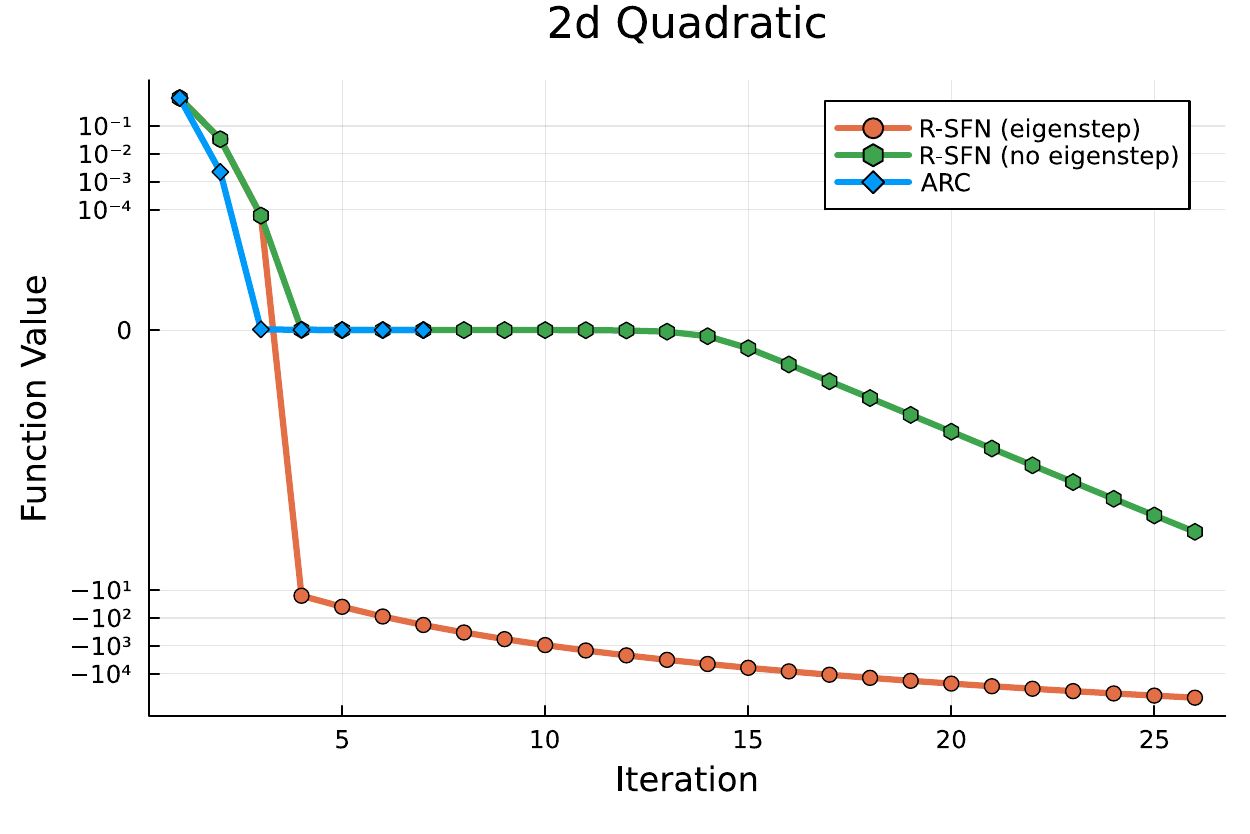}
            \caption{\small R-SFN and ARC optimization dynamics on a simple \(2\)-dimensional quadratic when initialized moderately close to a saddle point at \(\bm{x}=\bm{0}\). The \(y\)-axis is transformed via the map \(y \to \sinh^{-1}(y/a)\) (we use \(a=10^{-8}\)) in order to visualize the behavior across varying magnitudes in addition to the transition across the \(y=0\) boundary.}
            \label{fig:2d-quadratic}
        \end{figure}

        Building on the simple quadratic example in \Cref{sec:motivation}, in \Cref{fig:2d-quadratic} we consider the dynamics of three methods when initialized near the saddle point \(\bm{x}=\bm{0}\) with \(\gamma=1\). Starting from the initial point \(\bmsu{x}{1} = (1, 10^{-8})\), we compare R-SFN with a full eigendecomposition, with and without the perturbation from \Cref{rmk:eigen-sign-simplification}, against ARC. For R-SFN we also fix \(\widehat{M}_{(k)}=1\) since the adaptive strategy quickly sends this estimate to zero, resulting in effective but difficult-to-plot steps. We fix the absolute gradient tolerance to \(10^{-5}\) and relative gradient tolerance to \(0\), and for R-SFN, we set the curvature tolerance to \(10^{-5/2}\). Observe that the initial iterate is close to the "bad subspace" \((x_1, 0)\), but from our earlier analysis, one might assume all three methods would avoid the saddle point. However, because the ARC convergence criterion only relies on the gradient norm, it declares convergence too early. R-SFN avoids this by exploiting the negative curvature; with the eigenstep, the negative curvature is exploited much earlier in the process, easily avoiding the saddle point, but without the eigenstep, saddle avoidance is only possible due to the curvature-based convergence criterion.

        \subsection{CUTEst}\label{sec:cutest}

            As our main benchmark, we employ the CUTEst optimization suite: a large collection of non-linear optimization problems \parencite{gould2015cutest}. We interface with these problems using \emph{CUTEst.jl} \cite{julia-cutest} and use their provided functionality for gradient and Hessian-vector product computations. Only the unconstrained problems are selected, and a few are purposefully excluded\footnote{Problems \emph{10FOLDTRLS}, \emph{SCURLY30}, \emph{SCURLY20}, and \emph{SCURLY10} exhibit extremely large initial gradient norms; problem \emph{MUONSINELS} is one-dimensional.}, leaving us with 284, varying in dimension from 2 to 123,200. We further split this into 164 small (\(n \leq 99\)), 99 medium (\(100 \leq n \leq 9{,}999\)), and 21 large (\(n \geq 10{,}000\)) problems. All solvers are run for a maximum time limit of 600 seconds, or until \(\|\bmsu{g}{k}\| \leq g_{\text{tol}} := 10^{-5} + 10^{-6}\|\bmsu{g}{1}\|\), where R-SFN has the additional negative curvature requirement that \(\hatsigmamink{k} \geq -\sqrt{g_{\text{tol}}}\). We remark that in the results to follow, this extra criterion has a minor impact.

            First, in \Cref{tab:cutest}, we highlight the number of CUTEst problems solved by R-SFN and ARC, subdivided into the various problem size classifications. Additionally, we present results for SFN and a limited-depth R-SFN, the latter of which uses a fixed maximum Krylov subspace depth of \(\min\{n,1000\}\). For the small subset of CUTEst problems, we also display results from R-SFN using a full eigendecomposition. For both R-SFN methods, we present results both with and without the explicit perturbation from \Cref{lem:local-perturbed-descent}. The results suggest three relevant conclusions. First, the perturbation does indeed help, increasing the number of solvable problems, although it does not make a profound impact. Second, using Lanczos in lieu of a full eigendecomposition does not appear to hurt the results. Third, even with a limited maximum Krylov subspace depth, R-SFN actually outperforms the full-depth baseline. This is likely because increasing the Krylov subspace depth on larger problems can quickly increase the run-time, so even if greater accuracy in LFA is desirable on a per iteration scale, it reduces the total number of achievable iterations and the solver times out.

            \begin{table}[tbp]
                \centering
                \resizebox{\linewidth}{!}{%
                \begin{tabular}{lccccccc}
                    \toprule
                    \textbf{CUTEst Subset} & \textbf{SFN} & \multicolumn{2}{c}{\textbf{R-SFN-Eigen}} & \multicolumn{3}{c}{\textbf{R-SFN-LFA}} & \textbf{ARC} \\ 
                    \cmidrule(r){3-4} \cmidrule(lr){5-7}
                    & & Eigenstep & No Eigenstep & Eigenstep & No Eigenstep & Limited-depth & \\                   
                    \midrule\midrule
                    \textbf{Small (164)} & 151 & \textbf{162} & 157 & \textbf{162} & \textbf{162} & \textbf{162} & 160 \\
                    \textbf{Medium (99)} & 80 & --- & --- & 90 & 87 & \textbf{91} & 90 \\
                    \textbf{Large (21)} & 11 & --- & --- & 13 & 12 & 14 & \textbf{17} \\
                    \midrule\midrule
                    \textbf{Full (284)} & 242 & --- & --- & 265 & 261 & \textbf{267} & \textbf{267} \\
                    \bottomrule
                \end{tabular}
                }
                \caption{\small Number of problems solved in the CUTEst benchmark.
                The limited depth variant of R-SFN-LFA uses the negative eigenstep.}
                \label{tab:cutest}
            \end{table}

\begin{figure}[tbp]
                \centering
                \includegraphics[width=0.32\textwidth]{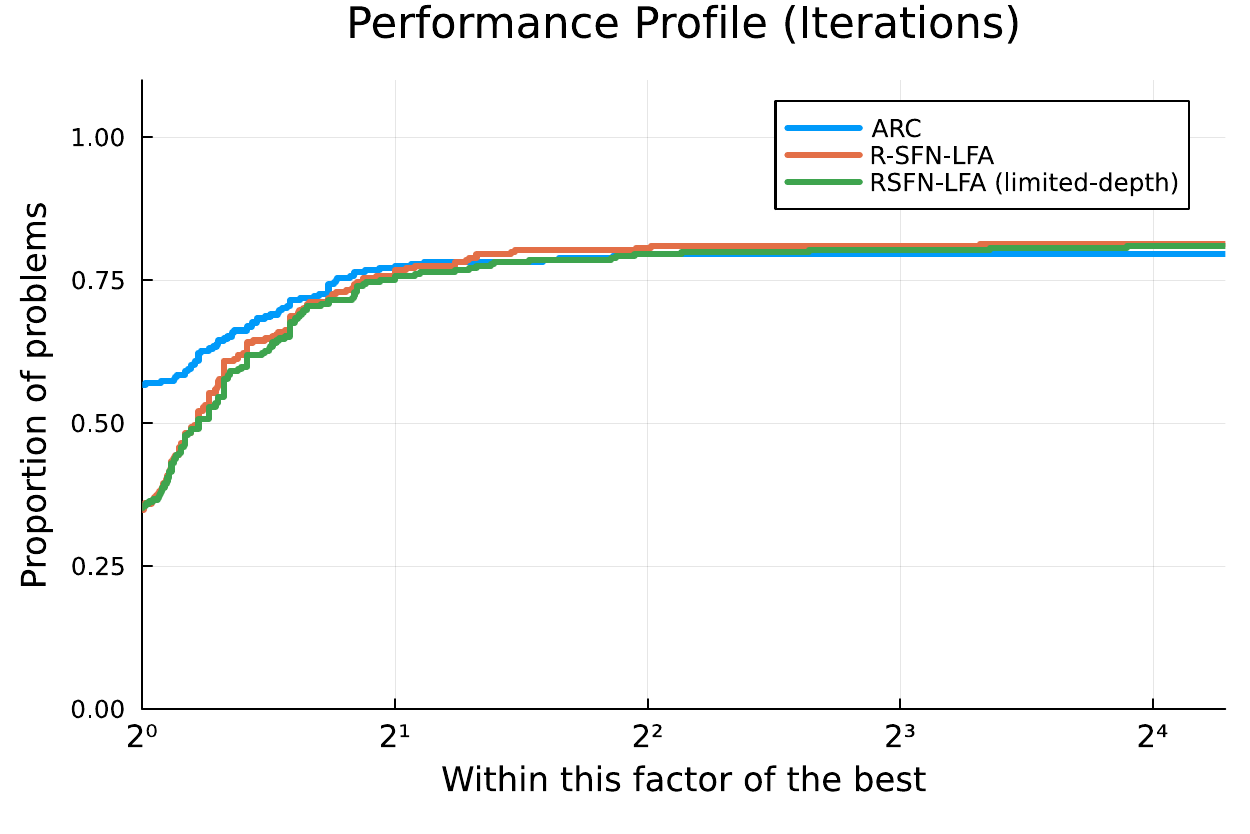}
                \hfill
                \includegraphics[width=0.32\textwidth]{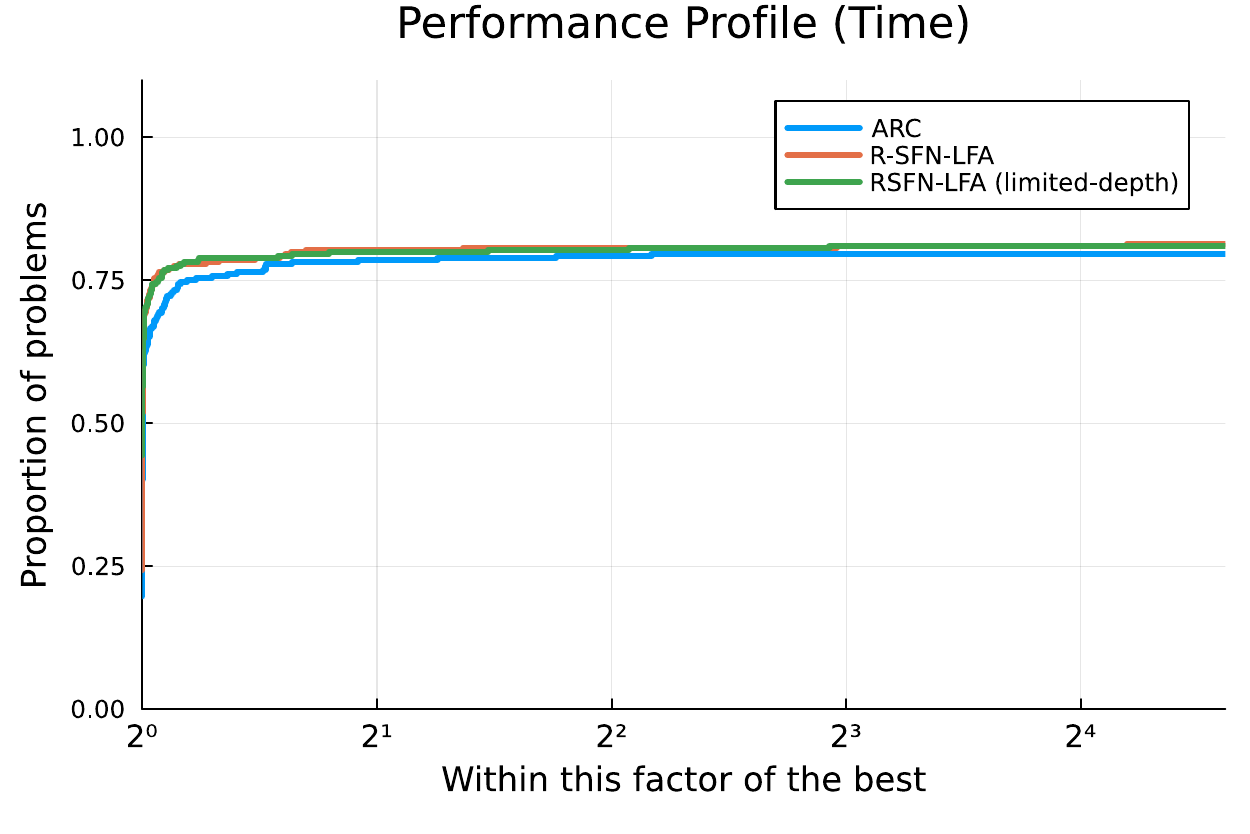}
                \hfill
                \includegraphics[width=0.32\textwidth]{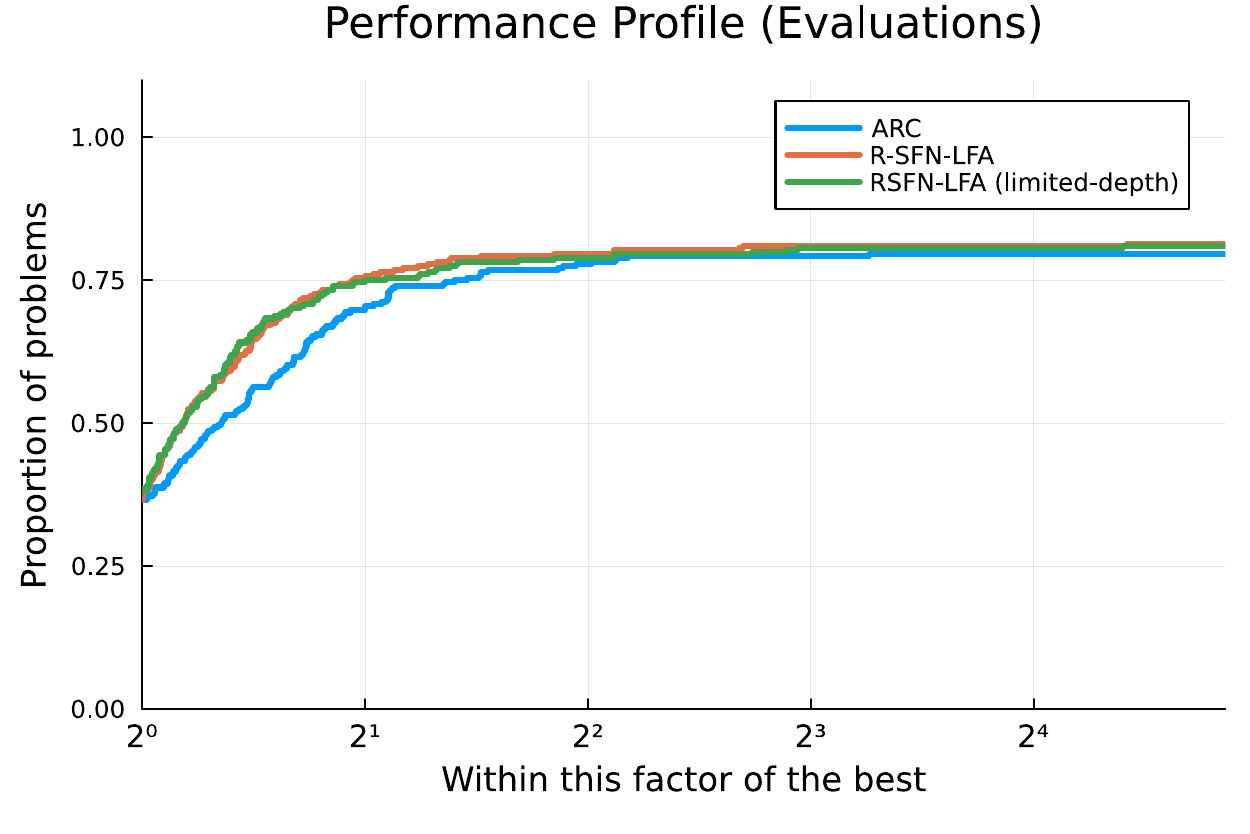}
                \caption{\small Performance profiles comparing ARC and R-SFN on the full CUTEst benchmark.}
                \label{fig:cutest-full}
            \end{figure}

            In \Cref{fig:cutest-full} we report the CUTEst results in the form of performance profiles \parencite{tits1996globally,dolan2002benchmarking} generated with \emph{SolverBenchmark.jl} \cite{julia-solverbenchmark}. A performance profile provides a tool for benchmarking a set of solvers \(\mathcal{S}\) against each other on a set of problems \(\mathcal{P}\), providing a measure of "real-world" performance.
            For a solver \(s\) and problem \(p\), the performance ratio and its distribution function are defined as
            \[
                r_{s,p} := \frac{c_{s,p}}{\min_{s'\in\mathcal{S}}\; c_{s',p}} \quad\&\quad \rho_s(\alpha) := \frac{1}{|\mathcal{P}|}\left|\{p\in\mathcal{P} : r_{s,p} \leq \alpha\}\right|
            \]
            for some cost metric \(c\). For the purposes of the performance profiles, we declare a problem solved by a given solver if said solver has converged and \((1-\tau)(f(\bmsu{x}{1}) - f_\star) \leq f(\bmsu{x}{1}) - f(\tilde{\bm{x}})\),
            where \(\tilde{\bm{x}}\) is the solver's converged solution and \(f_\star\) is the best objective value found by any solver. We borrow this criterion of relative progress from the concept of data profiles introduced in \parencite{more2009benchmarking}. This is extremely important when benchmarking non-convex solvers because convergence, or lack thereof, does not guarantee anything about global optimality. Thus, in addition to requiring convergence, we require that it achieve at least a \(1-\tau\) fraction of the best objective reduction obtained by any solver. We fix \(\tau = 10^{-5}\), and for a solver that fails to satisfy either of these conditions, we take \(c_{s,p}=\infty\).
            
            We consider three cost functions: iteration count, run-time, and Hessian-vector evaluations. While run-time is subject to variation due to external factors, we have taken great care to ensure a fair comparison. This includes a consistent custom implementation of all methods
            and execution in the same software/hardware environment. Overall, we see that R-SFN using LFA is competitive with ARC. ARC outperforms R-SFN in terms of total iterations, yet all methods generally have a comparable run-time. This suggests that R-SFN is generally faster per iteration. The evaluations profile likely explains where this speed improvement comes from, namely fewer Hessian-vector products, as this is the dominant computational cost in all methods.
            

    \section{Discussion}\label{sec:discussion}

        Although our practical implementation matches the theoretical analysis quite closely, the approximation error due to our inexact update with LFA is unaccounted for.
        Further, there is a strong coupling between the initial estimation and updating of the Hessian Lipschitz constant, the adaptive Krylov depth, and the linesearch procedure. It is likely that a more nuanced procedure which accounts for these interactions would perform significantly better.
        However, even with robust solutions to the aforementioned problems, LFA is still limited by two facts: the residual (or its norm) is difficult to compute exactly and very large Krylov subspace depths are still computationally burdensome.

    \section*{Acknowledgments}\label{sec:acknowledgments}

        We would like to thank Professor Heather Wilber at the University of Washington for insightful discussions surrounding the Lanczos function approximation error bound. Additionally, this work was facilitated by the advanced computational, storage, and networking infrastructure provided by the Hyak supercomputer system and funded by the Student Technology Fee (STF) at the University of Washington; and the Blanca condo computing resource at the University of Colorado Boulder, jointly funded by computing users and the University of Colorado Boulder.

        This report was prepared as an account of work sponsored by an agency of the United States Government. Neither the United States Government nor any agency thereof, nor any of their employees, makes any warranty, express or implied, or assumes any legal liability or responsibility for the accuracy, completeness, or usefulness of any information, apparatus, product, or process disclosed, or represents that its use would not infringe privately owned rights. Reference herein to any specific commercial product, process, or service by trade name, trademark, manufacturer, or otherwise does not necessarily constitute or imply its endorsement, recommendation, or favoring by the United States Government or any agency thereof. The views and opinions of authors expressed herein do not necessarily state or reflect those of the United States Government or any agency thereof.
    
    \printbibliography
    
    \begin{appendices}
    
        \section{Convergence}\label{app:convergence}
    
            \begin{proof}[Proof of \Cref{lem:gradient-relation}]
                For a perturbation \(\bmsu{\xi}{k} = \bm{0}\), we start with the following inequality which implies \Cref{eq:gradient-relation-1}:
                \[
                    \|\bmsu{r}{k}\| = \|\bmsu{B}{k}^{-1}\bmsu{g}{k}\| \overset{\text{\Cref{eq:quasi-hessian}}}{\leq} \frac{\|\bmsu{g}{k}\|}{\sqrt{\lambda_{(k)}}} .
                \]
                By definition of the update, the Fundamental Theorem of Calculus, and the triangle inequality, we have
                \begin{align*}
                    \|\bmsu{g}{k+1}\| &= \|\bmsu{g}{k+1}-\bmsu{g}{k} - \bmsu{B}{k}(\bmsu{x}{k+1} - \bmsu{x}{k})\| \\
                    &\leq \int_0^1 \|\bm{H}(\bmsu{x}{k} + t(\bmsu{x}{k+1}-\bmsu{x}{k})) - \bmsu{B}{k}\|\|\bmsu{x}{k+1}-\bmsu{x}{k}\|\; \D{t} \\
                    &= \int_0^1 \|\bm{H}_{\bm{z}} - \bmsu{B}{k}\| \|\bmsu{r}{k}\|\; \D{t} ,
                \end{align*}
                where we define \(\bm{z} = \bmsu{x}{k} + t\bmsu{r}{k} = t\bmsu{x}{k+1} + (1-t)\bmsu{x}{k}\). Add and subtract \(\bmsu{H}{k}\) to obtain
                \begin{align*}
                    \|\bm{H}_{\bm{z}} - \bmsu{B}{k}\| &\leq \|\bm{H}_{\bm{z}} - \bmsu{H}{k}\| + \|\bmsu{H}{k} - \bmsu{B}{k}\|\\
                    &\leq M_{(k)}\|\bm{z}-\bmsu{x}{k}\| + \left(\sqrt{\sigmamink{k}^2 + \lambda_{(k)}} - \sigmamink{k}\right) ,
                \end{align*}
                where we recall that \(M_{(k)}\) is the local Hessian Lipschitz constant. The bound on the second term follows because the two matrices are simultaneously diagonalizable, so the absolute value of the eigenvalues of \(\bmsu{H}{k} - \bmsu{B}{k}\) are \(|\sigma_{k_i} - \sqrt{\sigma_{k_i}^2 + \lambda_{(k)}}| \leq \sqrt{\sigmamink{k}^2 + \lambda_{(k)}} - \sigmamink{k}\). Finishing the integration yields
                \begin{equation}\label{eq:gradient-relation-intermediate}
                    \|\bmsu{g}{k+1}\| \leq \frac{1}{2}M_{(k)}\|\bmsu{r}{k}\|^2 + \left(\sqrt{\sigmamink{k}^2 + \lambda_{(k)}} - \sigmamink{k}\right)\|\bmsu{r}{k}\| .
                \end{equation}
                From the bound we have shown at the beginning and from \Cref{asm:bounded-updates}, we observe that
                \[
                    M_{(k)}\|\bmsu{r}{k}\| \leq \frac{M_{(k)}\|\bmsu{g}{k}\|}{\sqrt{\lambda_{(k)}}} \overset{\text{\Cref{eq:regularization-bound}}}{\leq} \sqrt{\lambda_{(k)}} .
                \]
                Plugging this into \Cref{eq:gradient-relation-intermediate} gives the desired bound of \Cref{eq:gradient-relation-2}.
                
                For a non-zero \(\bmsu{\xi}{k}\), noting that \(\bmsu{B}{k} \succeq \lambda_{(k)}^{1/2}\I\) by \Cref{eq:quasi-hessian} and hence \(\bmsu{B}{k}^{-1} \preceq \lambda_{(k)}^{-1/2}\I\), we obtain
                \[
                    \|\bmsu{B}{k}^{-1}\bmsu{g}{k}\| 
                    \le 
                    \frac{\|\bmsu{g}{k}\|}{\sqrt{\lambda_{(k)}}} 
                    \overset{\text{\Cref{eq:regularization}}}{=} 
                    \frac{\|\bmsu{g}{k}\|}{\sqrt{\widehat{M}_{(k)}\|\bmsu{g}{k}\|}} 
                    =
                    \frac{\sqrt{\|\bmsu{g}{k}\|}}{\sqrt{\widehat{M}_{(k)}}} 
                    \overset{\text{\Cref{eq:local-gradient-bound}}}{\leq} 
                    \frac{|\mu_{(k)}|}{6\widehat{M}_{(k)}} ,
                \]
                which follows from \Cref{asm:bounded-updates,asm:perturbation}. Combining this with \Cref{eq:perturbation-scale} guaranteed by \Cref{asm:perturbation}, which specifies the norm of the perturbation, using the triangle inequality we can bound the residual:
                \begin{equation}\label{eq:perturbed-residual-bound}
                    \|\bmsu{r}{k}\| = \|-\bmsu{B}{k}^{-1}\bmsu{g}{k} + \bmsu{\xi}{k}\| \leq \frac{13|\mu_{(k)}|}{6\widehat{M}_{(k)}} .
                \end{equation}
                \Cref{eq:lipschitz-hessian-taylor} gives \(\bmsu{g}{k+1} = \bmsu{g}{k} + \bmsu{H}{k}\bmsu{r}{k} + \bmsu{e}{k}\), where \(\|\bmsu{e}{k}\| \leq \tfrac{M_{(k)}}{2}\|\bmsu{r}{k}\|^2\). Observe that \(\bmsu{g}{k} + \bmsu{H}{k}\bmsu{r}{k} = (\I - \bmsu{H}{k}\bmsu{B}{k}^{-1})\bmsu{g}{k} + \bmsu{H}{k}\bmsu{\xi}{k}\), where the matrix in the first term has eigenvalues in \([0,2]\)
                since \(\bmsu{H}{k}\) and \(\bmsu{B}{k}\) are simultaneously diagonalizable. Thus, we obtain
                \begin{align*}
                    \|\bmsu{g}{k+1}\| &\leq 2\|\bmsu{g}{k}\| + \|\bmsu{H}{k}\bmsu{\xi}{k}\| + \frac{M_{(k)}}{2}\|\bmsu{r}{k}\|^2 \\
                    &\leq \frac{|\mu_{(k)}|^2}{18\widehat{M}_{(k)}} + \frac{2C|\mu_{(k)}|^2}{\widehat{M}_{(k)}} + \frac{169|\mu_{(k)}|^2}{72\widehat{M}_{(k)}}
                \end{align*}
                using \Cref{eq:local-gradient-bound,eq:perturbation-2,eq:perturbed-residual-bound}. This immediately implies the desired result of \Cref{eq:gradient-relation-3}.
            \end{proof}

            \begin{proof}[Proof of \Cref{thm:quadratic-conv}]
                By assumption and via continuity of eigenvalues, there exists a ball, \(\mathcal{B} := B(\bm{x}_\star)\), such that for \(\bm{x} \in \mathcal{B}\) we have \(\bm{0} \prec \tfrac{\sigma_\star}{2}\I \preceq \bm{H}(\bm{x})\),
                where \(\sigma_\star\) is the smallest eigenvalue of \(\bm{H}(\bm{x}_\star)\). Since by assumption \(\bmsu{x}{k} \to \bm{x}_\star\), there exists a \(k_0 \in \N\) such that \(\bmsu{x}{k} \in \mathcal{B}\) for \(k \geq k_0\). Importantly, the Hessian is positive definite on \(\mathcal{B}\), so no perturbation is applied.
                %
                Now, since \(0 < \sigma_\star/2 \leq \sigmamink{k}\), we can obtain the bound
                \begin{equation}\label{eq:eigenvalue-bound-quadratic}
                    \sqrt{\sigmamink{k}^2 + \lambda_{(k)}} - \sigmamink{k} = \sigmamink{k}\left( \sqrt{1 + \lambda_{(k)}/\sigmamink{k}^2} - 1 \right) \leq \frac{\lambda_{(k)}}{2\sigmamink{k}} \leq \frac{\lambda_{(k)}}{\sigma_\star} = \frac{M\|\bmsu{g}{k}\|}{\sigma_\star} ,
                \end{equation}
                where the first inequality follows from the concavity of \(\lambda \mapsto \sqrt{1+\lambda} - 1\), and the bound
                \begin{equation}\label{eq:residual-bound-quadratic}
                    \|\bmsu{r}{k}\| = \left\|\left(\bmsu{H}{k}^2 + \lambda_{(k)}\I\right)^{-1/2}\bmsu{g}{k}\right\| \leq \frac{2}{\sigma_\star}\|\bmsu{g}{k}\| .
                \end{equation}
                Plugging \Cref{eq:eigenvalue-bound-quadratic,eq:residual-bound-quadratic} into \Cref{eq:gradient-relation-intermediate}, for \(k \geq k_0\), we have \(\|\bmsu{g}{k+1}\| \leq \frac{4M\|\bmsu{g}{k}\|^2}{\sigma_\star^2}\).
                %
                %
            \end{proof}
            
        \section{Lanczos Function Approximation}\label{app:lfa}

            In \Cref{thm:lfa-error}, the parameters \(C\), \(w\), and \(S_i\) for \(i=0,\cdots,m\) are free to be chosen, but will affect the overall bound. We make particular and convenient choices in the proof of \Cref{thm:rsfn-error}.
            

            \begin{theorem}{Lanczos-FA Error \parencite{chen2022error}}{lfa-error}
                Let \(\bm{Z}\) be a Hermitian matrix and \(\varphi\) a function analytic in a neighborhood of the eigenvalues of \(\bm{Z}\) and \(\bm{T}_m\), with \(\Gamma\) a contour in this neighborhood enclosing these eigenvalues. Let \(\sigma_j(\cdot)\) denote the \(j\)th eigenvalue, and suppose that \(\Lambda(\bm{Z})\subset S_0\subset\R\) and \(\sigma_j(\bm{T}_m)\in S_j\subset\R\) for \(j=1,\ldots,m\), with \(w\notin \Lambda(\bm{Z})\cup\Lambda(\bm{T}_m)\). Define \(h_{w,z}(x) := (x-w)/(x-z)\) and \(|h|_S := \sup_{x\in S}|h(x)|\). Then
                \[
                    \|\varphi(\bm{Z})\bm{\omega}-\operatorname{lfa}_m(\varphi,\bm{Z},\bm{\omega})\| \leq \frac{1}{2\pi}\oint_\Gamma |\varphi(z)|\, |h_{w,z}|_{S_0}\prod_{j=1}^m|h_{w,z}|_{S_j}\, |\D{z}| \|\operatorname{err}_m(w,\bm{Z},\bm{\omega})\| ,
                \]
                where \(\operatorname{err}_m(w,\bm{Z},\bm{\omega}) := (\bm{Z}-w\I)^{-1}\bm{\omega}-\bm{Q}_m(\bm{T}_m-w\I)^{-1}\bm{Q}_m^*\bm{\omega}\) is the linear system error for computing \((\bm{Z}-w\I)^{-1}\bm{\omega}\) via the order-\(m\) Lanczos process.
            \end{theorem}

            \begin{proof}[Proof of \Cref{thm:rsfn-error}]
                Using \Cref{thm:lfa-error} we take \(w=0\), \(S_j=\{\sigma_j(\bm{T}_m)\}\), and \(S_0=\mathcal{I}(\bm{Z})\) as the eigenvalue range of \(\bm{Z}\). We use the double Hankel contour on the imaginary axis around the singularities of \(\varphi\) at \(\pm\im\sqrt{\lambda}\). On this contour, we can write
                \[
                    |h_{0,z}|_{S_0}\prod_{j=1}^m|h_{0,z}|_{S_j} \leq  \frac{\|\bm{Z}\|}{\sqrt{\|\bm{Z}\|^2 + y^2}}\prod_{j=1}^m\frac{|\sigma_j|}{\sqrt{\sigma_j^2 + y^2}}\leq \frac{\|\bm{Z}\|^{m+1}}{\left(\|\bm{Z}\|^2 + y^2\right)^{\frac{m+1}{2}}} ,
                \]
                and \(\left|\varphi(z)\right| = \left(y^2-\lambda\right)^{-1/2}\), where \(y=\Imag(z)\). Making the change of variables \(y=\sqrt{\lambda}\cosh(u)\) and recalling \(\kappa := \|\bm{Z}\|\lambda^{-1/2}\), the error\footnote{We drop the \(w=0\) argument from the error.} is \(\|\varphi(\bm{Z})\bm{\omega} - \operatorname{lfa}_m(\varphi,\bm{Z},\bm{\omega})\| \leq I_m\|\operatorname{err}_m(\bm{Z},\bm{\omega})\|\), where
                \[
                    I_m = \frac{4\|\bm{Z}\|^{m+1}}{2\pi}\int_{\sqrt{\lambda}}^\infty\frac{\left(y^2-\lambda\right)^{-1/2}}{\left(y^2+\|\bm{Z}\|^2\right)^{\frac{m+1}{2}}} \, \D{y}
                    = \frac{2}{\pi}\int_0^\infty\left(\frac{\kappa^2}{\kappa^2+\cosh^2(u)}\right)^{\frac{m+1}{2}} \, \D{u} .
                \]
                Applying Laplace's method at \(u=0\) as \(m\to\infty\) yields \Cref{eq:rsfn-asymptotic-error}. Moreover, the integrand is decreasing in \(m\), so taking \(m=1\) gives an upper bound. Substituting \(s=\tanh(u)\) then yields \Cref{eq:rsfn-approximation-error}:
                \[
                    I_1 = \frac{2}{\pi}\int_{0}^{1}\frac{\kappa^2}{1+\kappa^2-\kappa^2s^2} \, \D{s}
                    = \frac{2\kappa}{\pi\sqrt{1+\kappa^2}}\tanh^{-1}\left(\frac{\kappa}{\sqrt{1+\kappa^2}}\right)
                    = \frac{2\kappa\sinh^{-1}(\kappa)}{\pi\sqrt{1+\kappa^2}} .
                \]
            \end{proof}

    \end{appendices}
    
\end{document}